\documentclass[11pt]{article}

\usepackage[a4paper,margin=1in]{geometry}
\usepackage[T1]{fontenc}
\usepackage[utf8]{inputenc}
\usepackage{lmodern}
\usepackage{microtype}

\usepackage{amsmath,amssymb,amsthm,mathtools}
\usepackage{mathrsfs}
\usepackage{bm}
\usepackage{enumitem}
\usepackage{xcolor}
\usepackage{hyperref}
\usepackage[nameinlink,capitalize]{cleveref}
\usepackage{tikz-cd}
\usepackage{graphicx}
\usepackage{subcaption}
\usepackage{float}
\usepackage{algorithm}
\usepackage{algpseudocode}

\hypersetup{
    colorlinks=true,
    linkcolor=blue!60!black,
    citecolor=blue!60!black,
    urlcolor=blue!60!black,
    pdftitle={Working Title},
    pdfauthor={Your Name},
    pdfsubject={Probability Theory},
    pdfkeywords={probability, stochastic processes, random variables}
}

\theoremstyle{plain}
\newtheorem{theorem}{Theorem}[section]
\newtheorem{proposition}[theorem]{Proposition}
\newtheorem{lemma}[theorem]{Lemma}
\newtheorem{corollary}[theorem]{Corollary}

\newtheorem{conjecture}[theorem]{Conjecture}

\theoremstyle{definition}
\newtheorem{definition}[theorem]{Definition}

\theoremstyle{remark}
\newtheorem{remark}[theorem]{Remark}
\newtheorem{warning}[theorem]{Warning}

\newcommand{\R}{\mathbb{R}}
\newcommand{\N}{\mathbb{N}}

\newcommand{\1}{\mathbf{1}}

\newcommand{\dd}{\,\mathrm{d}}

\allowdisplaybreaks

\title{Interference Queueing Networks: A Mean-Field Approach in the Geometric Setting}
\author{
    Philippe Sarotte\thanks{INRIA, Paris}, 
    Nahuel Soprano-Loto\footnotemark[1], 
    François Baccelli\footnotemark[1]
}
\date{\today}

\begin{document}
\maketitle

\begin{abstract}
We propose a framework for evaluating the performance of wireless communication
networks beyond the classical full-buffer assumption, under which every
transmitter is continuously active. The network is modeled as a system of
\(N\) interacting queues with potentially heterogeneous arrival intensities.
In the general theoretical framework, the service rates are represented by partially decreasing functions with uniform limits, in the sense of
\cite{Borst_2007}. We further move beyond the Markovian setting by allowing the
arrival and service processes to be modulated by autonomous stationary ergodic
environments. Within this framework, we derive an analytical characterization
of the stability region (critical case excluded), in the sense of the finiteness of the minimal solution of the stationary equation, based on Loynes' construction. Our characterization
extends the results of \cite{Borst_2007} and reduces to them in the corresponding
Markovian setting.

We then instantiate this general framework in a bipolar wireless network whose
transmitter--receiver pairs are heterogeneously located on a torus. This model
captures point-to-point device-to-device communications and may also be viewed
as a simplified cellular model with one active user per cell. In this
specialization, the service rate of each queue is determined by the Shannon
capacity associated with its signal-to-interference-plus-noise ratio (SINR).
Since transmitters are active only when their queues are non-empty, the SINR,
and consequently the service rate, improves as neighboring queues become empty.
The resulting service-rate functions belong to the general class considered
above.

This wireless specialization extends
\cite{sarotte2026interferencequeueingnetworksreplica} by relaxing both the
symmetry assumptions on the spatial configuration of the
transmitter--receiver pairs and the assumption of a common arrival intensity.
Even in a simple setting with identical arrival intensities and no exogenous
environmental modulation, geometric heterogeneity can lead to counterintuitive
stability behavior: as the common traffic parameter increases, the order in
which queues become unstable need not coincide with the ordering induced by
their worst-case service rates under full network saturation.

To complement the stability analysis, we extend two
mean-field approximations previously introduced for
homogeneous wireless networks to the heterogeneous setting. These heuristics estimate the order in which queues stabilize,
give rough estimates of the stability region in large
heterogeneous wireless networks, and yield estimates of
steady-state performance metrics.

\end{abstract}


\newpage
\tableofcontents
\newpage

\bigskip

\section{Introduction}
\subsection{Motivation}

Classical performance models for wireless networks often rely on the
full-buffer assumption, under which every transmitter is permanently active.
Although convenient, this assumption neglects the interaction between traffic
dynamics and interference. In practice, transmitters alternate between active
and inactive periods as packets arrive at their queues and are transmitted. The set of
active interferers therefore evolves over time, causing the transmission rates
and queue occupancies to depend on one another.

This coupling raises fundamental questions for network dimensioning. In
particular, it is important to determine which traffic loads can be sustained
without congestion and how this admissible region depends on the interference
structure. Such an analysis can help assess whether full spectrum reuse is
viable or whether mechanisms such as admission control, interference-aware
scheduling, power control, interference cancellation, or spectrum partitioning
are required.

From a queueing perspective, the main difficulty is that the service rate of
each queue depends on the state of the other queues. A queue that becomes empty
removes one source of interference and may consequently improve the service
rates of several other queues. Conversely, a persistently backlogged queue may
alter the stability conditions experienced by the rest of the network. These
spatial and temporal dependencies generally prevent the queues from being
analyzed separately and make an explicit description of the joint dynamics
intractable.

To address this difficulty, we first formulate the problem as a general system
of interacting queues. The service allocations are described by
partially decreasing functions admitting uniform limits, in the sense of
\cite{Borst_2007}. This framework captures the essential monotonicity of
interference-limited systems: increasing the occupancy of one queue cannot
improve the service available to another. It also provides well-defined limiting
service allocations when subsets of queues become saturated.

We allow each queue to have its own nominal arrival intensity and permit the
arrival and service processes to be modulated by autonomous stationary ergodic
environments. This formulation accommodates temporal variations in traffic and
service conditions without requiring the queue-length process itself to be
Markovian. The resulting framework is sufficiently general to separate the
stability analysis from the details of a particular physical-layer model.

We then instantiate this framework through a bipolar wireless network consisting of
transmitter--receiver pairs sharing a common frequency band. The pairs are
heterogeneously located on a torus and need not be equally spaced. Each
transmitter stores incoming packets in a queue and is active only when that
queue is non-empty. When interference is treated as noise, the potential
transmission rate of a link is modeled through Shannon's formula as a function
of its signal-to-interference-plus-noise ratio (SINR). Consequently, the service
rate of each queue depends on both the current activity set and the spatial
configuration of the network.

This wireless specialization extends the symmetric model considered in
\cite{sarotte2026interferencequeueingnetworksreplica}. In the present setting,
queues may have different arrival intensities and transmitter--receiver
pairs may occupy arbitrary spatial positions. They can therefore experience
different interference environments, worst-case service rates, and stability
constraints. An interesting new feature is that geometric heterogeneity may cause queues to become unstable in an order that differs from
the ordering of their service rates under full network saturation.

The bipolar model captures point-to-point device-to-device communications and
may also be viewed as a simplified cellular model with one active user per
cell. Although deliberately stylized, it isolates the effects of geometry and
interference on queue stability and provides a tractable basis for studying
more realistic wireless systems.

\subsection{Related Work}

Stochastic analysis plays a central role in the performance evaluation of
telecommunication networks. It provides approximations and scaling laws that
identify the main factors governing network performance and can guide system
design without requiring costly deployment campaigns or extensive measurement
procedures; see, for example, \cite{10.1561/1300000026}.

A first line of research studies wireless networks with dynamic traffic, thereby
moving beyond the classical full-buffer assumption. In
\cite{sankararaman2017spatial}, files are transmitted over a device-to-device
network at rates determined by Shannon's formula, with transmitters distributed
over a bounded continuous spatial domain. A related model with deterministic
transmitter locations on a countably infinite space is considered in
\cite{sankararaman2019interference}. In cellular downlink networks,
\cite{alaammouri2020stability} studies a single-cell system, while
\cite{kaj2023retransmission,yang2018sir,bonaldWirelessData,Blaszczyszyn2014}
consider multi-cell systems with randomly located users and explicit
multiple-access mechanisms. These works illustrate the importance of jointly
accounting for traffic dynamics, transmitter activity, and interference.

A second line of research concerns general queueing networks with
state-dependent and mutually interacting service rates. In particular,
\cite{Borst_2007} considers partially decreasing service allocations
with uniform limits and provides a recursive stability characterization in a
Markovian setting. This abstract class of service functions is relevant to
wireless systems because the service available to a link typically decreases
when additional interfering queues become active. The general queueing framework
of the present paper builds on this structure. The main novelty is that the arrival and service
processes are allowed to be modulated by autonomous stationary ergodic environments.

The work most closely related to the wireless specialization considered here is
\cite{sarotte2026interferencequeueingnetworksreplica}. That paper studies a
homogeneous bipolar wireless network in which the service rates are directly
defined through Shannon's formula. Its symmetry assumptions make the queues
statistically equivalent and allow the stability analysis to be expressed in
terms of a common traffic parameter. It also introduces two mean-field-type
approximations that replace correlated quantities either by their averages or
by suitably chosen independent counterparts. The present paper differs from
\cite{sarotte2026interferencequeueingnetworksreplica} at two levels. At the
queueing-theoretic level, it replaces the purely Markovian formulation with a
framework driven by autonomous stationary ergodic arrival and service
environments. At the wireless-modeling level, it allows arbitrary spatial configurations and queue-specific nominal arrival intensities, where “nominal” refers to the baseline intensities before modulation by the external environment. The queues are
therefore no longer statistically equivalent, and their stability constraints
depend on their individual positions and traffic parameters. This loss of
symmetry also reveals instability patterns that cannot arise or cannot be
distinguished in the homogeneous model.
\subsection{Contributions}

The main contributions of this paper are as follows.

\begin{enumerate}
    \item We consider a general heterogeneous system of interacting queues whose
    service allocations are partially decreasing and admit uniform
    limits. We extend the stability analysis (critical case excluded), in the sense of convergence in distribution to a finite random limit when the system starts empty, to arrival and service processes
    modulated by autonomous stationary ergodic environments. Using Loynes'
    construction, we derive an analytical characterization of the stability
    region that recovers the Markovian results of \cite{Borst_2007} in the
    corresponding setting.

    \item We instantiate this general framework through a heterogeneous bipolar
    wireless network with Shannon-based transmission rates. This specialization
    extends \cite{sarotte2026interferencequeueingnetworksreplica} by allowing
    non-symmetric spatial configurations and heterogeneous nominal arrival
    intensities.

    \item We show that geometric heterogeneity alone can produce
    counterintuitive instability patterns. Even with identical nominal arrival
    intensities and no exogenous environmental modulation, queues need not
    become unstable in the order induced by their worst-case service rates.

    \item We construct two types of counterexamples to the ordering induced by
    worst-case service rates. The first construction is independent of the
    general stability-region characterization and yields arbitrarily large
    families of counterexamples. The second is derived from an explicit
    characterization of the first subregion of the stability region.

    \item Building on
    \cite{sarotte2026interferencequeueingnetworksreplica}, we extend two
    tractable mean-field approximations to the heterogeneous wireless setting.
    They provide heuristics for estimating the stabilization order and the stability region. They also allow us to evaluate each queue’s steady-state performance efficiently within its stability region.

    \item We provide a Jupyter notebook to reproduce our numerical simulations for different path-loss and service-rate functions:
\href{https://github.com/Philippe-Sarotte/Interference-Queueing-Networks-A-Mean-Field-Approach-in-the-Geometric-Setting}{GitHub repository}.
\end{enumerate}

In this paper, these mean-field approximations are primarily used as analytical and
computational tools. We focus on their application to heterogeneous networks,
while their general construction, mathematical foundations, and well-posedness
are not revisited in detail. See \cite{sarotte2026interferencequeueingnetworksreplica} ffor details of the construction and its well-posedness.

\subsection{Organization of the paper}

\Cref{sec:setting} introduces the general interacting queueing model, the
stationary ergodic arrival and service environments, and the assumptions on the
service-rate functions. It then presents the bipolar wireless specialization
and a Markovian representation of a simplified setting. The section concludes
with the definition of stability used throughout the paper.

In \Cref{sec:Stability zone}, we characterize the stability region (critical case excluded) of the
general system using Loynes' construction. We then show that this
characterization recovers the known Markovian results under the corresponding
assumptions. For the simplified wireless setting, we also formally define the
order in which queues become unstable along the common-load path.

\Cref{sec:order_of_explosion} applies these results to the bipolar network model
with identical nominal arrival intensities and no exogenous environmental
modulation. We provide two counterexamples showing that queues need not become
unstable in the order induced by their worst-case service rates. The first
counterexample is constructed independently of the general stability-region
characterization and leads to a procedure for generating arbitrarily large
families of counterexamples. The second counterexample is derived from an explicit characterization of the first subregion of the stability region. 

Finally, \Cref{sec:mean-field} introduces two mean-field approximations of the original
system in the stationary regime. We show how these approximations can be used
to estimate the order of instability and selected stationary performance
metrics.

\section{Setting, notation, and assumptions}
\label{sec:setting}

\begin{figure}[H]
    \centering
    \includegraphics[width=0.5\linewidth]{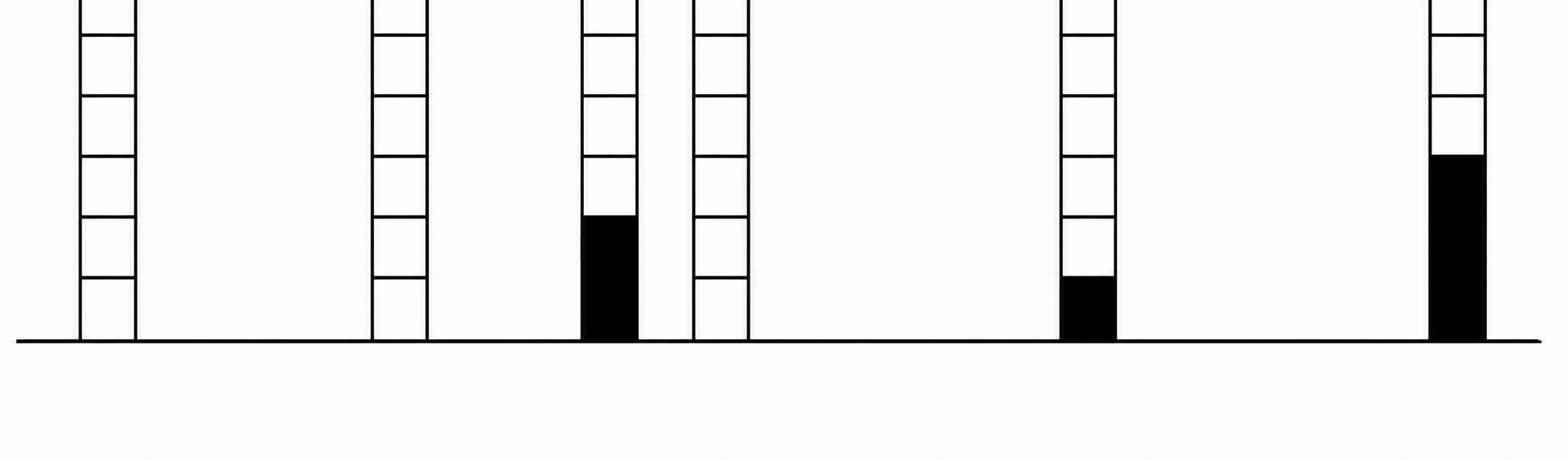}
    \caption{
        Geometric representation of the wireless network. The
        transmitter--receiver pairs may be irregularly positioned on the
        one-dimensional torus.
    }
    \label{fig:Figure 1}
\end{figure}

We consider a system of \(N\) interacting queues, indexed by
\[
    \mathcal{N}:=\{1,\ldots,N\}.
\]
In the wireless specialization introduced below, queue \(i\) is associated
with a transmitter--receiver pair whose reference position is denoted by
\(x_i\). These positions belong to the one-dimensional torus of size $T$
\[
    \mathbb{T}_T:=\mathbb{R}/(T\mathbb{Z}),
\]
which we identify with the interval \([0,T)\) with periodic boundary
conditions; see \Cref{fig:Figure 1}.

For \(x,y\in\mathbb{T}_T\), we denote by
\begin{align}
    d(x,y)
    &:=
    \min\bigl\{
        |x-y|,
        T-|x-y|
    \bigr\}
    \label{eq:torus-distance}
\end{align}
the circular distance on the torus. For notational convenience, we write
\begin{align}
    d(i,j):=d(x_i,x_j),
    \qquad i,j\in\mathcal{N}.
    \label{eq:indexed-distance}
\end{align}

The state of the queueing system at time \(t\geq 0\) is described by
\begin{align}
    Q(t)
    :=
    \bigl(Q_1(t),\ldots,Q_N(t)\bigr)
    \in\mathbb{Z}_+^N,
    \label{eq:queue-vector}
\end{align}
where \(Q_i(t)\) denotes the number of jobs present in queue \(i\) at
time \(t\).

\subsection{Class of service allocations}
\label{subsec:service-allocation-class}

We consider the class of partially decreasing service allocations
with uniform limits introduced in \cite{Borst_2007}. Let
\[
    \mu=(\mu_1,\ldots,\mu_N),
\]
where
\[
    \mu_i:\mathbb{Z}_+^N\longrightarrow\mathbb{R}_+
\]
denotes the potential service rate allocated to queue \(i\) as a function
of the queue-length vector.

\begin{definition}[Partial order on $\mathbb{N}^N$]
Take $a,b$ in $\mathbb{N}^N$. We say that  $a\preceq b$ if for any $i \in [1;N]$, $a_i \leq b_i$.
    
\end{definition}

\begin{definition}[Partially decreasing allocation]
    The allocation \(\mu\) is said to be \emph{partially decreasing} if,
    for every \(i\in\mathcal{N}\) and every \(x,y\in\mathbb{N}^N\),
    \[
        x\preceq y
        \quad\text{and}\quad
        x_i=y_i
        \quad\Longrightarrow\quad
        \mu_i(x)\geq\mu_i(y).
    \]
   
\end{definition}

Thus, increasing the occupancies of queues other than queue \(i\), while
keeping the occupancy of queue \(i\) fixed, cannot increase the service
rate allocated to queue \(i\).

For a subset \(\mathcal{S}\subseteq\mathcal{N}\), we use the notation
\(q_{\mathcal{S}}=(q_j)_{j\in\mathcal{S}}\). We interpret
\(\mathcal{S}\) as a set of queues whose occupancies tend jointly to
infinity.

\begin{definition}[Uniform limits]
    The allocation \(\mu\) is said to admit \emph{uniform limits} if,
    for every \(i\in\mathcal{N}\) and every
    \(\mathcal{S}\subseteq\mathcal{N}\), there exists a function
    \[
        \mu_i^{\mathcal{S}}
        :
        \mathbb{Z}_+^{\mathcal{S}^c}
        \longrightarrow
        \mathbb{R}_+
    \]
    such that
    \begin{align}
        \lim_{r\to\infty}
        \sup_{\substack{
            q_{\mathcal{S}^c}\in\mathbb{Z}_+^{\mathcal{S}^c}\\
            q_j\geq r,\;j\in\mathcal{S}
        }}
        \left|
            \mu_i(q)
            -
            \mu_i^{\mathcal{S}}(q_{\mathcal{S}^c})
        \right|
        =0.
        \label{eq:uniform-limits}
    \end{align}
\end{definition}

The function \(\mu_i^{\mathcal{S}}\) represents the limiting service
allocation experienced by queue \(i\) when all queues in
\(\mathcal{S}\) become saturated. 

For \(\mathcal{S}=\varnothing\), we use the convention
\[
    \mu_i^{\varnothing}=\mu_i.
\]

These assumptions capture the monotonic effect of interference in wireless
networks while providing the asymptotic structure required for the recursive
stability analysis developed in \Cref{sec:Stability zone}.

\begin{lemma}[Common bound on the departure rates]
Assume that $\mu$ admits uniform limits. Then
\[
    \overline{\mu}
    := \max_{i \in \mathcal{N}}
       \sup_{q \in \mathbb{Z}_+^N} \mu_i(q)
    < \infty.
\]
In particular,
\[
    \mu_i(q) \leq \overline{\mu}
    \qquad
    \text{for every } i \in \mathcal{N}
    \text{ and } q \in \mathbb{Z}_+^N.
\]
\end{lemma}

See Appendix A for the proof.

\subsection{General queueing dynamics}
\label{subsec:general-dynamics}

We now define the queueing dynamics in a general stationary ergodic random
environment.

For each \(i\in\mathcal{N}\), let \(A_i\) and \(D_i\) be Poisson random
measures on \(\mathbb{R}_+\times\mathbb{R}_+\) with intensity measure
\(\mathrm{d}s\,\mathrm{d}u\). We assume that the family
\[
    \bigl(A_i,D_i\bigr)_{i\in\mathcal{N}}
\]
is mutually independent.

Let
\[
    Z^a=(Z_i^a)_{i\in\mathcal{N}}
    \quad\text{and}\quad
    Z^d=(Z_i^d)_{i\in\mathcal{N}}
\]
denote the arrival and service environments, respectively. We assume that
the joint process
\begin{align}
    Z
    &:=
    (Z^a,Z^d)
    =
    \bigl(
        (Z_i^a)_{i\in\mathcal{N}},
        (Z_i^d)_{i\in\mathcal{N}}
    \bigr)
    \label{eq:joint-environment}
\end{align}
is a stationary and ergodic process with càdlàg paths in
$[0, 1]^{2N}$.

No independence is imposed between the coordinates of \(Z^a\) and \(Z^d\). We only assume that \(Z\) is
independent of the Poisson random measures
\[
    \bigl(A_i,D_i\bigr)_{i\in\mathcal{N}}
\]
and of the initial condition \(Q(0)\). We also assume that \(Q(0)\) is independent of all the other processes and is integrable. 

Let \(\lambda_i>0\) denote the nominal arrival intensity at queue \(i\). Here, “nominal” refers to the arrival intensity before modulation. Let $\mu$ be a partially decreasing service allocation admitting uniform limits.
The queue-length process is defined by
\begin{align}
    Q_i(t)
    &=
    Q_i(0)
    +
    \int_0^t
    \int_{\mathbb{R}_+}
    \mathbf{1}_{\{
        u\leq \lambda_i Z_i^a(s^-)
    \}}
    A_i(\mathrm{d}s,\mathrm{d}u)
    \notag\\
    &\quad
    -
    \int_0^t
    \int_{\mathbb{R}_+}
    \mathbf{1}_{\{Q_i(s^-)>0\}}
    \mathbf{1}_{\{
        u\leq Z_i^d(s^-)\mu_i(Q(s^-))
    \}}
    D_i(\mathrm{d}s,\mathrm{d}u),
    \label{eq:sde}
\end{align}
for every \(i\in\mathcal{N}\) and \(t\geq0\).

The first integral counts arrivals to queue \(i\), whose instantaneous
intensity is $\lambda_i Z_i^a(t)$.
The second integral counts service completions. Whenever queue \(i\) is
non-empty, its instantaneous departure intensity is $Z_i^d(t)\mu_i(Q(t))$.

Because \(Z_i^a,Z_i^d\in[0,1]\) and the service allocation is uniformly
bounded, all jump intensities are bounded. Hence, for every finite initial
condition, the Poissonian equation \eqref{eq:sde} defines a non-explosive
càdlàg process.

\begin{remark}
    As in \cite{sarotte2026interferencequeueingnetworksreplica},  the Poisson SDE representation makes the
coupling explicit.
 
\end{remark}

\subsection{Bipolar wireless specialization}
\label{subsec:bipolar-model}

We now specialize the general model to a bipolar wireless network in which
the queues interact through interference.

Each queue is associated with a single transmitter--receiver pair. A job
represents a file awaiting transmission, and a transmitter is active if and
only if its associated queue is non-empty.

The model relies on the following assumptions:

\begin{itemize}
    \item \textbf{One queue per wireless link.}
    Each queue is associated with one transmitter--receiver pair, and each
    transmitter serves at most one receiver at a time.

    \item \textbf{Short and homogeneous links.}
    All transmitter--receiver pairs have the same link length \(r_{link}>0\).
    This length is assumed to be small relative to the relevant
    inter-transmitter distances. Consequently, the interference experienced
    at a receiver is approximated by that experienced at the position of its
    associated transmitter.

    This approximation may be avoided by introducing separate transmitter
    and receiver locations. We retain the co-location approximation in order
    to isolate the effect of the transmitter geometry.

    \item \textbf{Homogeneous physical-layer parameters.}
    All links use the same transmit power, bandwidth, noise level, link
    length, propagation law, and rate-adaptation mechanism. Differences
    between their service rates therefore arise only from the spatial
    configuration, queue activity, and random service environments.

    \item \textbf{Full frequency reuse.}
    All links transmit over the same frequency band. No orthogonal resource
    allocation is used to suppress interference.

    \item \textbf{Arbitrary spatial configuration.}
    The link reference positions \(x_1,\ldots,x_N\) are arbitrarily placed
    on \(\mathbb{T}_T\) and need not be equally spaced. The toroidal geometry
    removes boundary effects and may be interpreted as a finite observation
    window embedded in a larger periodic network.

    \item \textbf{Interference treated as noise.}
    Simultaneous transmissions interfere with one another, and each receiver
    treats the aggregate interference as additional noise.

    \item \textbf{Ideal rate adaptation.}
    Rate adaptation is instantaneous and incurs no signaling or computational
    overhead. Each link transmits at the Shannon rate associated with its
    current signal-to-interference-plus-noise ratio.

    \item \textbf{Stationary ergodic modulation.}
    Traffic fluctuations at queue \(i\) are represented by \(Z_i^a\), whereas
    channel and service fluctuations are represented by \(Z_i^d\).
\end{itemize}

Let \(P>0\) be the common transmit power, \(B>0\) the system bandwidth,
\(N_0>0\) the noise power, $d(i,j)$ the distance between the i-th receiver and j-th transmitter, and \(l:\mathbb{R}_+\to\mathbb{R}_+\) the
path-loss function. For an activity set
\(\mathcal{A}\subseteq\mathcal{N}\), the Shannon transmission rate of link
\(i\in\mathcal{A}\) is
\begin{align}
    C_i(\mathcal{A})
    &=
    B\log_2\left(
        1+
        \frac{
            P l(r_{link})
        }{
            N_0+
            \displaystyle\sum_{j\in\mathcal{A}\setminus\{i\}}
            P l\bigl(d(i,j)\bigr)
        }
    \right).
    \label{eq:general-shannon-rate}
\end{align}

At the file level, we assume i.i.d. exponential service requirements
with mean $L$, independent of the arrival processes and the
environment. Files are served in first-come, first-served order,
without idling whenever the queue is nonempty.

By the memoryless property of exponential file sizes, the potential
completion rate of queue \(i\), measured in files per unit time, is
\begin{align}
    \mu_i(q)
    &:=
    \frac{B}{L}
    \log_2\left(
        1+
        \frac{
            P l(r_{link})
        }{
            N_0+
            \displaystyle\sum_{j\neq i}
            \mathbf{1}_{\{q_j>0\}}
            P l\bigl(d(i,j)\bigr)
        }
    \right).
    \label{eq:general-service-rate}
\end{align}

For notational convenience, we use 
\[  P=1, 
    \qquad
    L=1,
    \qquad
    l(r_{link})=1,
    \qquad
    N_0=1,
\]
Under this restrictive but more readable notation,
\begin{align}
    \mu_i(q)
    &=
    B
    \log_2\left(
        1+
        \frac{1}{
            1+
            \displaystyle\sum_{j\neq i}
            \mathbf{1}_{\{q_j>0\}}
            l\bigl(d(i,j)\bigr)
        }
    \right),
    \qquad q\in\mathbb{Z}_+^N.
    \label{eq:service-rate}
\end{align}

We assume that \(l\) is non-negative and finite at all pairwise distances
appearing in the finite network. If a more specific class
\(\mathcal{L}(A,C,r_0)\) is used, its definition is given separately. Examples of admissible attenuation functions include: \[
\mathcal{L}(A,C,r_0) \;=\; \left\{
\begin{aligned}
&\ell_1(r) = \frac{1}{\bigl(A \cdot \max(r,r_0)\bigr)^C}, \\[0.6em]
&\ell_2(r) = \frac{1}{\bigl(1 + A r\bigr)^C}, \\[0.6em]
&\ell_3(r) = A \, e^{-Cr}
\end{aligned}
\;\middle|\; A>0,\; C>0,\; r_0>0
\right\}.
\]

Thus, arrivals at queue \(i\) occur with instantaneous intensity $\lambda_i Z_i^a(t)$,
whereas, whenever queue \(i\) is non-empty, file completions occur with
instantaneous intensity $Z_i^d(t)\mu_i(Q(t))$.

\begin{proposition}
    The wireless service allocation
    \[
        \mu=(\mu_1,\ldots,\mu_N)
    \]
    defined by \eqref{eq:service-rate} is partially decreasing,
    and admits uniform limits.
\end{proposition}

\begin{proof}
    Fix \(i\in\mathcal{N}\). If \(q\leq q'\) componentwise and
    \(q_i=q_i'\), then
    \[
        \mathbf{1}_{\{q_j>0\}}
        \leq
        \mathbf{1}_{\{q_j'>0\}},
        \qquad j\neq i.
    \]
    Hence, the interference term in state \(q'\) is at least as large as
    the interference term in state \(q\). Since the mapping
    \[
        z\longmapsto B\log_2\left(1+\frac{1}{1+z}\right)
    \]
    is decreasing on \(\mathbb{R}_+\), it follows that
    \[
        \mu_i(q)\geq\mu_i(q').
    \]
    Thus, \(\mu\) is partially decreasing.

    Moreover,
    \[
        0<\mu_i(q)\leq B,
        \qquad q\in\mathbb{Z}_+^N,
    \]
    so the allocation is bounded.

    Finally, let \(\mathcal{S}\subseteq\mathcal{N}\). Once
    \(q_j\geq1\) for every \(j\in\mathcal{S}\), the contribution of these
    queues to the interference is constant. Therefore, for every \(r\geq1\),
    the limiting service allocation is exactly
    \begin{align}
        \mu_i^{\mathcal{S}}(q_{\mathcal{S}^c})
        &=
        B\log_2\left(
            1+
            \frac{1}{
                1+
                \displaystyle\sum_{j\in\mathcal{S}\setminus\{i\}}
                l\bigl(d(i,j)\bigr)
                +
                \displaystyle\sum_{j\in\mathcal{S}^c\setminus\{i\}}
                \mathbf{1}_{\{q_j>0\}}
                l\bigl(d(i,j)\bigr)
            }
        \right).
        \label{eq:wireless-limiting-allocation}
    \end{align}
    The convergence is therefore uniform and, in fact, becomes exact as
    soon as all coordinates in \(\mathcal{S}\) are positive.
\end{proof}

\subsection{Simplified Markovian model}
\label{subsec:markovian-description}

We now introduce a simplified version of the wireless model. This setting
will allow us to compare our results with those of \cite{Borst_2007} and
to define the order in which queues become unstable along a common-load
path.

We assume that the random environments are constant:
\begin{align}
    Z_i^a(t)=Z_i^d(t)=1,
    \qquad
    i\in\mathcal{N},\quad t\geq0.
    \label{eq:constant-environment}
\end{align}
We also assume that the arrival rates are homogeneous:
\begin{align}
    \lambda_i=\lambda,
    \qquad i\in\mathcal{N}.
    \label{eq:homogeneous-arrivals}
\end{align}

Under these assumptions, in \cite{sarotte2026interferencequeueingnetworksreplica} we show that the queue-length process \(Q\) is a
continuous-time Markov chain on \(\mathbb{Z}_+^N\). Its infinitesimal
generator is given, for every  measurable bounded function
\(f:\mathbb{Z}_+^N\to\mathbb{R}\), by
\begin{align}
    \mathcal{L}f(q)
    &=
    \lambda
    \sum_{i=1}^N
    \bigl[
        f(q+e_i)-f(q)
    \bigr]
    +
    \sum_{i=1}^N
    \mu_i(q)
    \mathbf{1}_{\{q_i>0\}}
    \bigl[
        f(q-e_i)-f(q)
    \bigr],
    \label{eq:generator}
\end{align}
where \(e_i\) denotes the \(i\)-th canonical basis vector of
\(\mathbb{R}^N\).

For each \(i\in\mathcal{N}\), define
\begin{align}
    \xi_i^N
    &:=
    \sum_{j\neq i}
    l\bigl(d(i,j)\bigr).
    \label{eq:max-interference}
\end{align}
This is the total interference experienced by link \(i\) when all other
queues are non-empty.

Because the queues may be irregularly positioned on the torus,
\(\xi_i^N\) may depend on \(i\). In particular, the system need not be
invariant under rotations or permutations of the queue indices.

The worst-case service rate of queue \(i\), attained when all other queues
are non-empty, is
\begin{align}
    \mu_i^*
    &:=
    B\log_2\left(
        1+\frac{1}{1+\xi_i^N}
    \right).
    \label{eq:min-service-rate}
\end{align}

The best-case service rate, attained in the absence of interference, is
the same for all queues:
\begin{align}
    \mu^{**}
    &:=
    B\log_2(2)
    =
    B.
    \label{eq:max-service-rate}
\end{align}

Consequently, for every \(q\in\mathbb{Z}_+^N\) and every
\(i\in\mathcal{N}\),
\begin{align}
    \mu_i^*
    \leq
    \mu_i(q)
    \leq
    \mu^{**}
    =
    B.
    \label{eq:service-rate-bounds}
\end{align}

In particular,
\begin{align}
    \overline{\mu}
    &:=
    \sup_{\substack{
        q\in\mathbb{Z}_+^N\\
        i\in\mathcal{N}
    }}
    \mu_i(q)
    =
    B
    <
    \infty.
    \label{eq:uniform-service-bound}
\end{align}

\subsection{Stability}
\label{subsec:stability-preliminaries}

Because the queues are irregularly positioned on the torus, different
queues may have different stability conditions.

Moreover, in the general random-environment setting, the queue-length
process \(Q\) alone need not be Markovian. Even in the simplified Markovian
setting, defining stability only through positive recurrence of the full
vector-valued process would not directly describe intermediate regimes in
which some queues are stable while others are unstable.

We therefore adopt the following notion of stability, following
\cite{Borst_2007}.

\begin{definition}[Stability]
    Let \(X=(X(t))_{t\geq0}\) be a stochastic process taking values in a
    Polish space \(E\). We say that \(X\) is \emph{stable} if the family
    of probability distributions $\bigl\{
            \mathcal{L}(X(t)):t\geq0
        \bigr\}$ is tight on \(E\).
\end{definition}

For an \(\mathbb{Z}_+\)-valued process \(X\), this is equivalent to
\begin{align}
    \lim_{K\to\infty}
    \sup_{t\geq0}
    \mathbb{P}\bigl(X(t)>K\bigr)
    =0.
    \label{eq:scalar-tightness}
\end{align}

Since the number of queues is finite, the vector-valued process
$Q=(Q_1,\ldots,Q_N)$ is stable if and only if each coordinate process \(Q_i\) is stable. Indeed,
coordinatewise tightness implies joint tightness by the union bound.

More generally, for \(\mathcal{S}\subseteq\mathcal{N}\), we say that the
queues in \(\mathcal{S}\) are stable if the subprocess $
    Q_{\mathcal{S}}
    :=
    (Q_i)_{i\in\mathcal{S}}
$
is stable.

In the particular case of an irreducible, non-explosive continuous-time
Markov chain on a countable state space, stability in the above sense is
equivalent to positive recurrence; see, for example,
\cite{kallenberg2021foundations}. Thus, in the simplified Markovian setting,
stability of all queue-length components is equivalent to positive
recurrence of the full queue-length process.

\begin{remark}
    Stability in the sense of tightness is stronger than requiring a process
    to visit bounded sets infinitely often. Repeated returns to small
    queue-length values do not preclude excursions whose magnitudes or
    durations increase over time. Such behavior is compatible with null
    recurrence and does not imply tightness of the family of one-time
    marginal distributions.
\end{remark}

\begin{remark}
    In general, stability defined in terms of tightness is weaker than the property we will establish, namely convergence in distribution of the queue-length process to a finite random variable. We adopt this notion of stability as tightness to facilitate comparison with \cite{Borst_2007}. In our setting, however, it will turn out to be equivalent to convergence in distribution to a finite random variable.
\end{remark}

\section{Analytical expression of the stability zone}\label{sec:Stability zone}

We return to the general queueing dynamics and
characterize the stability region when the system starts
empty. The characterization involves quantities that are
usually difficult to compute. Section 5 develops
approximations for the wireless model.

\subsection{Stationary ergodic framework}
\label{subsec:stationary-framework}

We now formulate the dynamics of \Cref{eq:queue-dynamics} within a
stationary ergodic framework, which will allow us to use Loynes'
construction.

Let
\begin{align}
    E:=\mathbb{R}_+\times\mathbb{R},
\end{align}
where the first coordinate represents a mark and the second coordinate
represents time.

We denote by \(\mathbb{M}(E)\) the space of locally finite point
measures on \(E\). Every \(\omega\in\mathbb{M}(E)\) can be written as
\begin{align}
    \omega=\sum_{k\in \mathbb{Z}}\delta_{(u_k,t_k)}
\end{align}

We equip \(\mathbb{M}(E)\) with the canonical \(\sigma\)-algebra
\begin{align}
    \mathcal{M}(E)
    :=
    \sigma\left(
        \omega\longmapsto\omega(B)
        \,;\,
        B\in\mathcal{B}(E)
    \right).
\end{align}

Let
\begin{align}
    \mathbb{D}_N
    :=
    \mathbb{D}\bigl(\mathbb{R},[0,1]^N\bigr)
\end{align}
denote the space of càdlàg functions from \(\mathbb{R}\) to
\([0,1]^N\), equipped with its Borel \(\sigma\)-algebra
\(\mathcal{D}_N\), associated with the Skorokhod topology.

We consider the canonical measurable space
\begin{align}
    \Omega
    &:=
    \mathbb{M}(E)^{2N}
    \times
    \mathbb{D}_N
    \times
    \mathbb{D}_N,
    \label{eq:canonical-space}\\
    \mathcal{F}
    &:=
    \mathcal{M}(E)^{\otimes 2N}
    \otimes
    \mathcal{D}_N
    \otimes
    \mathcal{D}_N.
\end{align}

An element of \(\Omega\) is denoted by
\begin{align}
    \omega
    =
    \bigl(
        \omega_1^a,\ldots,\omega_N^a,
        \omega_1^d,\ldots,\omega_N^d,
        z^a,z^d
    \bigr).
\end{align}
The point measures
\(\omega_1^a,\ldots,\omega_N^a\) drive the arrival processes, whereas
\(\omega_1^d,\ldots,\omega_N^d\) drive the potential departure
processes. The trajectories \(z^a\) and \(z^d\) represent the arrival
and departure environments, respectively.
\begin{remark}
    In what follows, we sometimes abuse notation using $\omega_i^a, \omega_j^d,z^a$ or $z^d$ either as component of $\omega$ or as the random variable  which is the projection of $\omega$ on one of it's coordinate. 
\end{remark}

\begin{remark}
    Let $\mathcal{F}_t$ be the $\sigma$-field generated by the
restrictions of the point measures $\omega^a_1,\ldots,\omega^a_{N}$, $\omega^d_1\ldots,\omega^d_N$ to
$\mathbb{R}_+ \times (-\infty,t]$ and by $(z^a_i(s))_{s \leq t}$ and $(z^d_i(s))_{s \leq t}$.
Adapted and predictable refer to this filtration.
\end{remark}
For every \(i\in\{1,\ldots,N\}\), let \(\mathbb{P}_i^a\) and
\(\mathbb{P}_i^d\) denote the laws of Poisson random measures on \(E\)
with intensity measure $\mathrm{d}u\,\mathrm{d}t$.

Let \(\mathbb{P}_Z\) denote the joint law of \((Z^a,Z^d)\) on
\(\mathbb{D}_N\times\mathbb{D}_N\) and assume that it is stationary ergodic under the time shift define below.

The Poisson random measures are assumed to be mutually independent and
independent of the environment. We therefore define
\begin{align}
    \mathbb{P}
    :=
    \left(
        \bigotimes_{i=1}^N \mathbb{P}_i^a
    \right)
    \otimes
    \left(
        \bigotimes_{i=1}^N \mathbb{P}_i^d
    \right)
    \otimes
    \mathbb{P}_Z.
    \label{eq:canonical-probability}
\end{align}

\begin{definition}[Time shift on point measures]
    For \(s\in\mathbb{R}\) and \(\omega\in\mathbb{M}(E)\), define the
    time shift \(\theta_s\omega\) by
    \begin{align}
        (\theta_s\omega)(A\times B)
        :=
        \omega\bigl(A\times(B+s)\bigr)
    \end{align}
    for all Borel sets \(A\subseteq\mathbb{R}_+\) and
    \(B\subseteq\mathbb{R}\).

    Equivalently, if
    \begin{align}
        \omega=\sum_{k\in \mathbb{Z}}\delta_{(u_k,t_k)},
    \end{align}
    then
    \begin{align}
        \theta_s\omega
        =
        \sum_{k\in \mathbb{Z}}\delta_{(u_k,t_k-s)}.
    \end{align}
\end{definition}

Thus, under the shift \(\theta_s\), time \(s\) becomes the new time
origin.

\begin{definition}[Time shift on càdlàg paths]
    For \(s\in\mathbb{R}\) and \(z\in\mathbb{D}_N\), define
    \(\widetilde{\theta}_s z\in\mathbb{D}_N\) by
    \begin{align}
        \bigl(\widetilde{\theta}_s z\bigr)(t)
        :=
        z(t+s),
        \qquad t\in\mathbb{R}.
    \end{align}
\end{definition}

The common time shift on \(\Omega\) is defined by
\begin{align}
    \Theta_s\omega
    :=
    \bigl(
        \theta_s\omega_1^a,\ldots,\theta_s\omega_N^a,
        \theta_s\omega_1^d,\ldots,\theta_s\omega_N^d,
        \widetilde{\theta}_s z^a,
        \widetilde{\theta}_s z^d
    \bigr).
    \label{eq:common-shift}
\end{align}

The family \((\Theta_s)_{s\in\mathbb{R}}\) forms a measurable flow:
\begin{align}
    \Theta_0
    &=
    \operatorname{Id},
    &
    \Theta_{s+t}
    &=
    \Theta_s\circ\Theta_t,
    \qquad s,t\in\mathbb{R}.
\end{align}

\subsubsection{Regular configurations}

Since \(\mathbb{M}(E)\) is the space of locally finite point measures,
local finiteness is already built into the definition of the canonical
space.

Let \(\Omega_0\subseteq\Omega\) be the set of configurations for which
the union of the \(2N\) point measures is simple in time. More
precisely, \(\omega\in\Omega_0\) if, for every \(m\in\mathbb{N}\), no
two distinct points in the restrictions of $\omega_1^a,\ldots,\omega_N^a,
    \omega_1^d,\ldots,\omega_N^d $
to $ [0,m]\times[-m,m] $
have the same time coordinate.

Since the intensity measure
\(\mathrm{d}u\,\mathrm{d}t\) is diffuse and the number of point
measures is finite, $\mathbb{P}(\Omega_0)=1.$
Moreover, \(\Omega_0\) is invariant under time shifts:
\[
    \Theta_t\Omega_0=\Omega_0,
    \qquad t\in\mathbb{R}.
\]

In what follows, all pathwise statements are understood to hold on
\(\Omega_0\).

\begin{proposition}
    The measure-preserving dynamical system
    \begin{align}
        \bigl(
            \Omega,
            \mathcal{F},
            \mathbb{P},
            (\Theta_t)_{t\in\mathbb{R}}
        \bigr)
    \end{align}
    is stationary and ergodic.
\end{proposition}

\begin{proof}
    The law of a Poisson random measure on
    \(\mathbb{R}_+\times\mathbb{R}\) with intensity measure
    \(\mathrm{d}u\,\mathrm{d}t\) is invariant under time translations.
    Moreover, the corresponding dynamical system is mixing, and hence
    ergodic, under the time-shift flow.

    Since the \(2N\) Poisson random measures are independent, their
    joint dynamical system is also mixing.

    By assumption, the joint environment \((Z^a,Z^d)\) is stationary
    and ergodic under the common time shift. It is also independent of
    the Poisson random measures. Consequently, the product of the
    mixing Poissonian system and the ergodic environmental system is
    ergodic under the common time shift.

    Finally, both the Poissonian law and the environmental law are
    invariant under time shifts. Their product measure \(\mathbb{P}\)
    is therefore invariant under \((\Theta_t)_{t\in\mathbb{R}}\).
    Hence the resulting dynamical system is stationary and ergodic.
\end{proof}

\subsection{Loynes' construction}

Fix an initial time $s\in\R$ and an initial state $a=(a_1,\ldots,a_N)\in\N^N.$
For $t\geq s$, the queue-length process
\[
    Q^{a,s}(t,\omega)
    =
    \bigl(
        Q_1^{a,s}(t,\omega),\ldots,Q_N^{a,s}(t,\omega)
    \bigr)
\]
is defined through the following equation:
\begin{align}
    Q_i^{a,s}(t,\omega)
    &=
    a_i
    +
    \int_{(s,t]}\int_{\R^+}
        \1_{\{u\leq z^a_i(r^-)\lambda_i\}}
        \,\omega^a_i(\dd u,\dd r)
    \label{eq:queue-dynamics}
    \\
    &\quad
    -
    \int_{(s,t]}\int_{\R^+}
        \1_{\{u\leq z^d_i(r^-)\mu_i(Q^{a,s}(r^-,\omega))\}}
        \1_{\{Q_i^{a,s}(r^-,\omega)>0\}}
        \,\omega^d_{i}(\dd u,\dd r).
    \notag
\end{align}

The initial condition is $Q^{a,s}(s,\omega)=a.$

\begin{proposition}[Pathwise existence and uniqueness]
For every $\omega\in\Omega_0$, every $s\in\R$ and every
$a\in\N^N$, equation \eqref{eq:queue-dynamics} admits a unique
càdlàg solution.
\end{proposition}

\begin{proof}
Let
$
    L
    :=
    \max\{\max_i
        \lambda_i,\overline{\mu}
    \}.
$

On a bounded time interval $[s,t]$, only points belonging to
$
    [0,L]\times[s,t]
$
can affect the dynamics. Since $\omega\in\Omega_0$, there are only
finitely many such points and no two relevant points have the same time
coordinate.

The path can therefore be constructed recursively by ordering the
relevant points according to their time coordinates and applying the
corresponding deterministic update rule.

Uniqueness follows because the initial condition, the driving point
measures and the update rule uniquely determine the state after every
jump.
\end{proof}

To simplify the notation, for $z\geq t$ we define
\[
    \mu_i^{a,t}(z,\omega)
    :=
    \mu_i\bigl(Q^{a,t}(z,\omega)\bigr).
\]

\paragraph{Pathwise properties}

\begin{lemma}[Monotonicity]
Let $a,b\in\N^N$ satisfy $a\preceq b$. Then, for every
$\omega\in\Omega_0$, every $s\in\R$ and every $t\geq s$,
\[
    Q^{a,s}(t,\omega)
    \preceq
    Q^{b,s}(t,\omega).
\]
\end{lemma}

\begin{proof}
Couple both processes using the same Poisson point measures and the same environment.
The coupling argument in \cite{sarotte2026interferencequeueingnetworksreplica} requires only that the
service allocation be partially decreasing.
\end{proof}

\begin{lemma}[Shift covariance]
For every $\omega\in\Omega_0$, $a\in\N^N$, $s\leq t$ and
$t'\in\R$,
\[
    Q^{a,s}(t,\omega)
    =
    Q^{a,s-t'}(t-t',\Theta_{t'}\omega).
\]
\end{lemma}

\begin{proof}
Under the shift $\Theta_{t'}$, the Poisson points whose time coordinates
belong to $(s,t]$ are mapped to points with time coordinates in
$(s-t',t-t']$. Same goes for the environment $Z$.

The shifted process therefore satisfies the same pathwise equation as
a process starting from $a$ at time $s-t'$. Pathwise uniqueness yields
the result.
\end{proof}

\begin{lemma}[Flow property]
For every $\omega\in\Omega_0$ and every $s\leq r\leq t$,
\[
    Q^{a,s}(t,\omega)
    =
    Q^{Q^{a,s}(r,\omega),r}(t,\omega).
\]
\end{lemma}

\begin{proof}
Both processes have the same state at time $r$ and use the same
Poisson points after time $r$. The equality follows from pathwise
uniqueness.
\end{proof}

\paragraph{Monotone limits}

Let
\[
    \bar{\N}:=\N\cup\{+\infty\}.
\]

We equip $\bar{\N}^N$ with the coordinatewise order.

\begin{remark}
If a non-decreasing sequence $(x_n)$ in $\N$ converges in $\bar{\N}$ to
$x$, then:
\begin{enumerate}[label=(\roman*)]
    \item if $x<+\infty$, there exists $n_0$ such that
    \[
        x_n=x
        \qquad\text{for every }n\geq n_0;
    \]

    \item if $x=+\infty$, then, for every $H<+\infty$, there exists
    $n_0$ such that
    \[
        x_n>H
        \qquad\text{for every }n\geq n_0.
    \]
\end{enumerate}

The same statement holds coordinatewise in $\bar{\N}^N$. Since the
number of coordinates is finite, one may choose a common $n_0$ for all
coordinates.
\end{remark}

\begin{lemma}[Convergence for earlier starting times]
Fix $\omega\in\Omega_0$ and $z\in\R$. Then
\[
    T\longmapsto Q^{0,-T}(z,\omega)
\]
is non-decreasing for all $T$ such that $-T\leq z$. Consequently,
\[
    Q^{0,-T}(z,\omega)
    \uparrow
    Q^{0,-\infty}(z,\omega)
    \in\bar{\N}^N.
\]
\end{lemma}

\begin{proof}
Let $0\leq T\leq T'$ and assume that $-T\leq z$. By the flow property,
\[
    Q^{0,-T'}(z,\omega)
    =
    Q^{Q^{0,-T'}(-T,\omega),-T}(z,\omega).
\]

Since
\[
    Q^{0,-T'}(-T,\omega)\succeq0,
\]
monotonicity with respect to the initial condition gives
\[
    Q^{0,-T'}(z,\omega)
    \succeq
    Q^{0,-T}(z,\omega).
\]

The monotone limit therefore exists in $\bar{\N}^N$.
\end{proof}

\begin{corollary}
Fix $\omega\in\Omega_0$, $i\in\{1,\ldots,N\}$, and $z\in\mathbb{R}$.
Then $\mu_i^{0,-t}(z,\omega)$ converges as $t\to\infty$.
We denote its limit by $\mu_i^{0,-\infty}(z,\omega)$.
\end{corollary}

\begin{proof}
Let
\[
    J
    :=
    J_\infty\bigl(Q^{0,-\infty}(z,\omega)\bigr)
    =
    \bigl\{
        j\in\{1,\ldots,N\} :
        Q_j^{0,-\infty}(z,\omega)=+\infty
    \bigr\},
\]
and let $J^c:=\{1,\ldots,N\}\setminus J$.

By Remark~3.10, there exists $T$ such that, for every $t\geq T$
and every $j\in J^c$,
\[
    Q_j^{0,-t}(z,\omega)
    =
    Q_j^{0,-\infty}(z,\omega)
    <+\infty.
\]
Moreover, for every $j\in J$,
\[
    Q_j^{0,-t}(z,\omega)\longrightarrow+\infty
    \qquad\text{as }t\to\infty.
\]

Consequently, the uniform limit property of $\mu_i$ associated
with the subset $J$ implies the existence of the desired limit.
Using the notation of Definition~2.3, this limit is
\[
    \mu_i^{0,-\infty}(z,\omega)
    =
    \mu_i^J\!\left(
        \bigl(Q_j^{0,-\infty}(z,\omega)\bigr)_{j\in J^c}
    \right).
\]
\end{proof}

\begin{lemma}[Convergence for increasing initial conditions]
Let $f:\R\longrightarrow\N^N$ be non-decreasing and denote by
\[
    l:=\lim_{t\to\infty}f(t)\in\bar{\N}^N
\]
its coordinatewise limit. Fix $\omega\in\Omega_0$, $t'\in\R$ and
$z\geq t'$. Then
\[
    t\longmapsto Q^{f(t),t'}(z,\omega)
\]
is non-decreasing. Consequently, it converges in $\bar{\N}^N$ to a
limit denoted by
\[
    Q^{l,t'}(z,\omega).
\]
\end{lemma}

\begin{proof}
For $t_1\leq t_2$,
\[
    f(t_1)\preceq f(t_2).
\]
Monotonicity with respect to the initial condition gives
\[
    Q^{f(t_1),t'}(z,\omega)
    \preceq
    Q^{f(t_2),t'}(z,\omega).
\]
The coordinatewise limit therefore exists in $\bar{\N}^N$.
\end{proof}

\begin{corollary}
Fix $\omega\in\Omega_0$, $i\in\{1,\ldots,N\}$,
$t'\in\mathbb{R}$, and $z\geq t'$.
Then $\mu_i^{f(t),t'}(z,\omega)$ converges as $t\to\infty$.
We denote its limit by $\mu_i^{l,t'}(z,\omega)$.
\end{corollary}

\begin{proof}
The argument is the same as in the preceding corollary.
Let
\[
    J
    :=
    J_\infty\bigl(Q^{l,t'}(z,\omega)\bigr)
    =
    \bigl\{
        j\in\{1,\ldots,N\} :
        Q_j^{l,t'}(z,\omega)=+\infty
    \bigr\},
\]
and let $J^c:=\{1,\ldots,N\}\setminus J$.

The coordinates indexed by $J^c$ eventually coincide with their
finite limits, whereas those indexed by $J$ tend to $+\infty$.
The uniform limit property of $\mu_i$ associated with $J$
therefore gives, using the notation of Definition~2.3,
\[
    \mu_i^{l,t'}(z,\omega)
    =
    \mu_i^J\!\left(
        \bigl(Q_j^{l,t'}(z,\omega)\bigr)_{j\in J^c}
    \right).
\]
\end{proof}
\begin{warning}
Whenever we use the notation
$
    Q^{0,-\infty}(z,\omega)
$
or
$
    Q^{l,t'}(z,\omega),
$
where $l$ has at least one component equal to $+\infty$, this notation
does not represent a solution of \eqref{eq:queue-dynamics} starting from
an ordinary $\N^N$-valued initial condition. It denotes the monotone
limit defined above.

However, the following lemma shows that the monotone limit $Q^{0,-\infty}$ is a solution of \eqref{eq:queue-dynamics} in $\bar{\mathbb{N}}^N$. We used an AI tool to help formalize the argument,
particularly the step concerning convergence of the
threshold indicators.

\end{warning}

\begin{lemma}[Dynamics of the limit]
There exists $\Omega_1 \subseteq \Omega_0$ such that $\mathbb{P}(\Omega_1)=1$, and for any $\omega \in \omega_1$, for every $t\geq 0$ and $i\in\{1,\ldots,N\}$,
\begin{align*}
Q_i^{0,-\infty}(t,\omega)
&= Q_i^{0,-\infty}(0,\omega)
\\
&\quad
+ \int_{(0,t]}\int_{\mathbb R_+}
    \mathbf 1_{\{u\leq \lambda_i z_i^a(r^-)\}}
    \,\omega^a_i(\mathrm du,\mathrm dr)
\\
&\quad
- \int_{(0,t]}\int_{\mathbb R_+}
    \mathbf 1_{\{
        u\leq z_i^d(r^-)
        \mu_i^{0,-\infty}(r^-,\omega)
    \}}
    \mathbf 1_{\{Q_i^{0,-\infty}(r^-,\omega)>0\}}
    \,\omega^d_{i}(\mathrm du,\mathrm dr).
\end{align*}
If a coordinate is infinite, this identity is understood
in $[0,\infty]$, with the conventions
$\infty+a=\infty$ and $\infty-a=\infty$ for finite $a$.
\end{lemma}

\begin{proof}
Take $\omega \in \Omega_0$ and $i\in\{1,\ldots,N\}$.
For brevity, write
\[
q_i^{(n)}(r)=Q_i^{0,-n}(r,\omega),
\qquad
q_i(r)=Q_i^{0,-\infty}(r,\omega),
\]
and define
\begin{align*}
H_i^{(n)}(r)
&=z_i^d(r^-)\mu_i^{0,-n}(r^-,\omega),
\\
H_i(r)
&=z_i^d(r^-)\mu_i^{0,-\infty}(r^-,\omega).
\end{align*}
We also set
\begin{align*}
A_i(t)
&=
\int_{(0,t]}\int_{\mathbb R_+}
    \mathbf 1_{\{u\leq \lambda_i z_i^a(r^-)\}}
    \,\omega^a_i(\mathrm du,\mathrm dr),
\\
B_i^{(n)}(t)
&=
\int_{(0,t]}\int_{\mathbb R_+}
    \mathbf 1_{\{u\leq H_i^{(n)}(r)\}}
    \mathbf 1_{\{q_i^{(n)}(r^-)>0\}}
    \,\omega^d_{i}(\mathrm du,\mathrm dr),
\\
B_i(t)
&=
\int_{(0,t]}\int_{\mathbb R_+}
    \mathbf 1_{\{u\leq H_i(r)\}}
    \mathbf 1_{\{q_i(r^-)>0\}}
    \,\omega^d_{i}(\mathrm du,\mathrm dr).
\end{align*}
By the flow property,
\[
q_i^{(n)}(t)
=
q_i^{(n)}(0)+A_i(t)-B_i^{(n)}(t).
\]

By Lemma~3.11 and Corollary~3.12, 
 for any $r\in(0,\infty)$,
\[
q_i^{(n)}(r^-)\uparrow q_i(r^-),
\qquad
H_i^{(n)}(r)\longrightarrow H_i(r).
\]
In particular, since the queue length are  are integer-valued,
\[
\mathbf 1_{\{q_i^{(n)}(r^-)>0\}}
\longrightarrow
\mathbf 1_{\{q_i(r^-)>0\}}.
\]

It remains to handle the threshold indicators. The only possible difficulty occurs when $u = H_i(r)$. In that
case, $H_i^(n)(r)$ may approach $u$ from below without ever
reaching it. We show that the event on which no Poisson
atom lies on this graph has probability one and is invariant
under time shifts.

For each $n$, the process
\[
r\longmapsto
z_i^d(r)\mu_i^{0,-n}(r,\omega)
\]
is adapted and càdlàg. Its left-limit process
$H_i^{(n)}$ is therefore predictable.
Consequently, $H_i$ is predictable as a pointwise limit
of predictable processes.

The compensation formula yields
\begin{align*}
&\mathbb E\left[
    \int_{(-\infty,\infty)}\int_{\mathbb R_+}
    \mathbf 1_{\{u=H_i(r)\}}
    \,\omega^d_{i}(\mathrm du,\mathrm dr)
\right]
\\
&\qquad =
\mathbb E\left[
    \int_{-\infty}^\infty\int_{\mathbb R_+}
    \mathbf 1_{\{u=H_i(r)\}}
    \,\mathrm du\,\mathrm dr
\right]
=0,
\end{align*}
since a singleton has zero Lebesgue measure.
Thus, there exists $\Omega_1 \subseteq \Omega_0$, such that for $\omega \in \Omega_1$ no atom $(u,r)$ of $\omega^d_{i}$
with $r\in(-\infty,\infty)$ satisfies $u=H_i(r)$. It is clearly shift invariant since the shift will only move the point right or left but not vertically. 
Hence for $\omega \in \Omega_1$, for any $i \in [1;N]$ and $t\geq0$, for $r\leq t$
\[
\mathbf 1_{\{u\leq H_i^{(n)}(r)\}}
\longrightarrow
\mathbf 1_{\{u\leq H_i(r)\}}.
\]

Since $z_i^d(r) \in [0;1]$ and $\mu_i^{0,-n}(r,\omega)\leq \overline{\mu}$ for all $n$ and $r \in [0;t]$
\[
0\leq H_i^{(n)}(r)\leq \overline{\mu}
\qquad
\text{for all }n\text{ and }r\in(0,t].
\]
The integrands defining $B_i^{(n)}(t)$ are therefore
dominated by $\mathbf 1_{\{u\leq \overline{\mu}\}}$.
Moreover,
\[
\int_{(0,t]}\int_{\mathbb R_+}
\mathbf 1_{\{u\leq \overline{\mu}\}}
\,\omega^d_{i}(\mathrm du,\mathrm dr)
<\infty\]
Dominated convergence, applied pathwise with respect
to $\omega^d_{i}$, gives
\[
B_i^{(n)}(t)\longrightarrow B_i(t).\]

Since $A_i(t)$ and $B_i(t)$ are finite,
passing to the limit in the flow identity gives
\[
q_i(t)=q_i(0)+A_i(t)-B_i(t).
\]
which proves the claim.
\end{proof}

\paragraph{Loynes' construction}

For $t\geq0$, $\omega \in \Omega_1$ define
\[
    M_t(\omega)
    :=
    Q^{0,0}(t,\Theta_{-t}\omega)
    =
    Q^{0,-t}(0,\omega),
\]
where the last equality follows from shift covariance.

\begin{definition}[Loynes' variable]
For every $\omega\in\Omega_1$, define
\[
    M_\infty(\omega)
    :=
    \lim_{t\to\infty}M_t(\omega)
    =
    \sup_{T\geq0}Q^{0,-T}(0,\omega).
\]

The limit is taken in $\bar{\N}^N$.
\end{definition}

\begin{remark}
The variable $M_\infty$ is measurable. Indeed, by monotonicity,
$
    M_\infty
    =
    \sup_{n\in\N}M_n,
$ which is a countable supremum of measurable random variables.
\end{remark}

\begin{remark}
By uniqueness of the monotone limit,
\[
    M_\infty(\omega)
    =
    Q^{0,-\infty}(0,\omega).
\]
\end{remark}

\begin{theorem}[Stationary Loynes' solution]
For every $t'\geq0$ and  $\omega \in \Omega_1$,
\begin{align}
    Q^{M_\infty(\omega),0}(t',\omega)
    =
    M_\infty(\Theta_{t'}\omega).
    \label{eq:statio_plus}
\end{align}
\end{theorem}

\begin{proof}
For $\omega \in \Omega_1$ and $t,t'\geq0$, the flow property and shift covariance yield
\begin{align}
    M_{t+t'}(\Theta_{t'}\omega)
    =
    Q^{M_t(\omega),0}(t',\omega).
    \label{eq:statio}
\end{align}

Letting $t\to\infty$, the left-hand side converges to
$M_\infty(\Theta_{t'}\omega)$, while the right-hand side converges, by
Lemma 3.13, to
$Q^{M_\infty(\omega),0}(t',\omega)$. Hence
\[
    M_\infty(\Theta_{t'}\omega)
    =
    Q^{M_\infty(\omega),0}(t',\omega).
\]
By Lemma 3.16, the right-hand side solves \eqref{eq:queue-dynamics}, so the identity gives a stationary solution. 
\end{proof}

\begin{warning}
At this stage, one cannot conclude that
\[
    M_\infty\in\N^N
    \qquad\text{almost surely}.
\]
Some coordinates of $M_\infty$ may be equal to $+\infty$. The goal is
to distinguish which coordinates are finite and which are infinite for
a given value of $\lambda=(\lambda_1,\ldots,\lambda_N)$.
\end{warning}

\begin{remark}
Fix $z\geq0$ and $\omega\in\Omega_1$. For every $t\geq0$, the flow
property gives
\[
    Q^{0,-t}(z,\omega)
    =
    Q^{M_t(\omega),0}(z,\omega).
\]
Passing to the limit yields
\[
    Q^{0,-\infty}(z,\omega)
    =
    Q^{M_\infty(\omega),0}(z,\omega).
\]
Consequently, for every $i\in\{1,\ldots,N\}$,
\[
    \mu_i^{0,-\infty}(z,\omega)
    =
    \mu_i^{M_\infty(\omega),0}(z,\omega).
\]
\end{remark}

\begin{theorem}[Minimality]
Let
\[
    Z:\Omega\longrightarrow\bar{\N}^N
\]
be another stationary solution, meaning that, almost
surely, the following identity holds for every $t\geq 0$
\[
    Q^{Z(\omega),0}(t,\omega)
    =
    Z(\Theta_t\omega).
\]
 Then
\[
    M_\infty(\omega)\preceq Z(\omega)
    \qquad\mathbb{P}\text{-almost surely}.
\]
\end{theorem}

\begin{proof}
Take $\omega \in \Omega_1$. Applying the stationary equation to $\Theta_{-T}\omega$ and using shift
covariance gives
\[
    Z(\omega)
    =
    Q^{Z(\Theta_{-T}\omega),-T}(0,\omega).
\]

Since
\[
    0\preceq Z(\Theta_{-T}\omega),
\]
monotonicity yields
\[
    Q^{0,-T}(0,\omega)
    \preceq
    Z(\omega).
\]

Letting $T\to\infty$ gives
\[
    M_\infty(\omega)\preceq Z(\omega).
\]
\end{proof}

\begin{corollary}
If, for some $i$,
\[
    M_{\infty,i}=+\infty
    \qquad\mathbb{P}\text{-almost surely},
\]
then no stationary solution can have a finite $i$-th coordinate.
\end{corollary}

For every $i\in\{1,\ldots,N\}$, define
\[
    A_i
    :=
    \{M_{\infty,i}=+\infty\}.
\]

\begin{lemma}
For every $i\in\{1,\ldots,N\}$, the event $A_i$ is invariant under every
time shift $\Theta_t$.
\end{lemma}

\begin{proof}
Fix $t \geq 0$. By the stationary Loynes' equation,
\[
    M_\infty(\Theta_t\omega)
    =
    Q^{M_\infty(\omega),0}(t,\omega).
\]
Since only finitely many jumps can affect the $i$-th coordinate during
the bounded interval $(0,t]$, if $M_{\infty,i}(\omega)=+\infty$, then
\[
    Q_i^{M_\infty(\omega),0}(t,\omega)=+\infty.
\]
Thus, if $\omega\in A_i$, then $\Theta_t\omega\in A_i$.

Now fix $t \leq 0$. For every $t' \geq 0$,
\[
    M_{t',i}(\Theta_t\omega)
    \geq
    M_{t'-t,i}(\omega)-\omega^a_i([0;\lambda_i] \times[t;0]).
\]
Letting $t'\to\infty$ yields
\[
    M_{\infty,i}(\Theta_t\omega)
    \geq
    M_{\infty,i}(\omega)-\omega^a_i([0;\lambda_i] \times[t;0]).
\]
Again, since only finitely many events occur in a bounded interval,
if $\omega\in A_i$, then $\Theta_t\omega\in A_i$.

Therefore, for every $t\in\mathbb{R}$, $\omega$ in $A_i$
ensures that $\Theta_t\omega$ also belongs to $A_i$.
Conversely, if $\Theta_t\omega\in A_i$, applying the same argument
to $\Theta_t\omega$ with the shift $\Theta_{-t}$ shows that
$\omega\in A_i$. Hence
\[
    \Theta_t^{-1}A_i=A_i
    \qquad\text{for every }t\in\mathbb{R}.
\]
\end{proof}

\begin{corollary}
For every $i$,
\[
    \mathbb{P}(M_{\infty,i}=+\infty)\in\{0,1\}.
\]
\end{corollary}

\begin{proof}
The event $A_i$ is invariant and the underlying dynamical system is
ergodic.
\end{proof}

Define the deterministic set
\[
    J_\infty(\lambda)
    :=
    \left\{
        i\in\{1,\ldots,N\}:
        \mathbb{P}(M_{\infty,i}=+\infty)=1
    \right\}.
\]

Then
\[
    \mathbb{P}\left(
        \bigcap_{i\in J_\infty(\lambda)}
        \{M_{\infty,i}=+\infty\}
        \cap
        \bigcap_{i\notin J_\infty(\lambda)}
        \{M_{\infty,i}<+\infty\}
    \right)
    =1.
\]

Thus, for fixed $\lambda$, the set of infinite coordinates is almost
surely deterministic.

By monotonicity with respect to $\lambda$, if
$
    i\notin J_\infty(\lambda_0),
$ then
$
    i\notin J_\infty(\lambda)$
    for every $\lambda\leq\lambda_0 
$ for the partial order on $\mathbb{R}^N.$

\subsubsection{Marginal stability criterion}

For each $i\in\{1,\ldots,N\}$, define
\[
    \widehat{\mu}_i(\omega)
    :=
    \mu_i^{0,-\infty}(0,\omega).
\]

Since
\[
    0\leq
    \widehat{\mu}_i
    \leq
    \overline{\mu},
\]
the random variable $\widehat{\mu}_i$ is integrable.

\begin{remark}
    One has to keep in mind that $\widehat{\mu}_i$ depends on $\lambda$.
\end{remark}

\begin{proposition}[Necessary condition for an infinite coordinate]
Take $\lambda=(\lambda_1,\ldots,\lambda_N)$.
If
\[
    i\in J_\infty(\lambda),
\]
then
\[
    \mathbb{E}[z^d_i(0)\widehat{\mu}_i]
    \leq
    \lambda_i\mathbb{E}[z^a_i(0)] 
\]
Consequently,
$
    \lambda_i\mathbb{E}[z^a_i(0)]<\mathbb{E}[z^d_i(0)\widehat{\mu}_i]
    $ implies $
    i\notin J_\infty(\lambda).
$
\end{proposition}

\begin{proof}
Take $\omega \in \Omega_1$. For $t,t'\geq0$, Equation \eqref{eq:statio} gives
\begin{align}
    M_{t+t',i}(\Theta_{t'}\omega)
    &=
    M_{t,i}(\omega)
    +
    \int_{(0,t']}\int_{\R^+}
        \1_{\{u\leq z^a_i(z^-)\lambda_i\}}
        \,\omega^a_i(\dd u,\dd z)
    \notag\\
    &\quad
    -
    \int_{(0,t']}\int_{\R^+}
        \1_{\{
            u\leq z^d_i(z^-)\mu_i^{M_t(\omega),0}(z^-,\omega)
        \}}
        \1_{\{
            Q_i^{M_t(\omega),0}(z^-,\omega)>0
        \}}
        \,\omega^d_{i}(\dd u,\dd z).
\end{align}

Since
\[
    M_{t+t'}(\Theta_{t'})
    \overset{d}{=}
    M_{t+t'}
\]
and
\[
    M_t(\omega)\preceq M_{t+t'}(\omega),
\]
we have
\[
    \mathbb{E}[M_{t+t',i}(\Theta_{t'})]
    -
    \mathbb{E}[M_{t,i}]
    \geq0.
\]
Therefore,
\begin{align}
    &\mathbb{E}\left[
        \int_{(0,t']}\int_{\mathbb{R}^+}
        \1_{\{
            u\leq z^d_i(z^-)\mu_i^{M_t(\omega),0}(z^-,\omega)
        \}}
        \1_{\{
            Q_i^{M_t(\omega),0}(z^-,\omega)>0
        \}}
        \,\omega^d_{i}(\dd u,\dd z)
    \right]
    \leq
    \lambda_i\mathbb{E}[z^a_i(0)] t'.
\end{align}

The random integrals are dominated by
\[
    \int_{(0,t']}\int_{\mathbb{R}^+}
        \1_{\{u\leq\overline{\mu}\}}
        \,\omega_{N+i}(\dd u,\dd z),
\]
which is integrable. The dominated convergence theorem combined with the same arguments as in the proof of Lemma 3.16 yields
\begin{align}
    &\mathbb{E}\left[
        \int_{(0,t']}\int_{\mathbb{R}^+}
        \1_{\{
            u\leq z^d_i(z^-)\mu_i^{M_\infty(\omega),0}(z^-,\omega)
        \}}
        \1_{\{
            Q_i^{M_\infty(\omega),0}(z^-,\omega)>0
        \}}
        \,\omega^d_{i}(\dd u,\dd z)
    \right]
    \leq
    \lambda_i\mathbb{E}[z^a_i(0)] t'.
\end{align}

If $i\in J_\infty(\lambda)$, then
\[
    M_{\infty,i}=+\infty
    \qquad\mathbb{P}\text{-almost surely}.
\]
The stationary Loynes' equation consequently gives
\[
    Q_i^{M_\infty(\omega),0}(z,\omega)=+\infty
\]
for every $z\geq0$, on an event of probability one. Hence
\[
    \1_{\{
        Q_i^{M_\infty(\omega),0}(z^-,\omega)>0
    \}}
    =1.
\]

The integrand is bounded and predictable, so the
compensation formula gives:
\begin{align}
    &\mathbb{E}\left[
        \int_{(0,t']}\int_{\mathbb{R}^+}
        \1_{\{
            u\leq z^d_i(z^-)\mu_i^{M_\infty(\omega),0}(z^-,\omega)
        \}}
        \,\omega^d_{i}(\dd u,\dd z)
    \right]
    \notag\\
    &=
    \mathbb{E}\left[
        \int_0^{t'}
        z^d_i(z)\mu_i^{M_\infty(\omega),0}(z,\omega)
        \,\dd z
    \right].
\end{align}

Moreover,
\[
    \mu_i^{M_\infty(\omega),0}(z,\omega)
    =
    \mu_i^{0,-\infty}(z,\omega)
    =
    \widehat{\mu}_i(\Theta_z\omega).
\]
\[z^d_i(z)=\tilde{\theta}_zz^d_i(0)\]
By stationarity,
\[
    \mathbb{E}\left[
        \int_0^{t'}
        (z^d_i(0)\widehat{\mu}_i)\Theta_z
        \,\dd z
    \right]
    =
    t'\mathbb{E}[z^d_i(0)\widehat{\mu}_i].
\]

It follows that
\[
    t'\mathbb{E}[z^d_i(0)\widehat{\mu}_i]
    \leq
    \lambda_i\mathbb{E}[z^a_i(0)] t',
\]
and therefore
\[
    \mathbb{E}[z^d_i(0)\widehat{\mu}_i]
    \leq
    \lambda_i\mathbb{E}[z^a_i(0)].
\]
\end{proof}

We used an AI tool to help formulate the final step of the next
proof, where convergence in probability rules out a strictly
positive lower limit.
\begin{proposition}[Necessary condition for a finite coordinate]
Take $\lambda=(\lambda_1,\ldots,\lambda_N)$.
If
\[
    i\notin J_\infty(\lambda),
\]
then
\[
    \lambda_i\mathbb{E}[z^a_i(0)]
    \leq
    \mathbb{E}[z^d_i(0)\widehat{\mu}_i].
\]
Consequently,
$
    \lambda_i\mathbb{E}[z^a_i(0)]>\mathbb{E}[z^d_i(0)\widehat{\mu}_i]
    $ implies $
    i \in J_\infty(\lambda).
$
\end{proposition}

\begin{proof}
Assume that $i\notin J_\infty(\lambda)$. Then
\[
    M_{\infty,i}<+\infty
    \qquad\mathbb{P}\text{-almost surely}.
\]

Define the arrival process
\[
    A_i(t)
    :=
    \int_{(0,t]}\int_{\mathbb{R}^+}
        \1_{\{u\leq z^a_i(z^-)\lambda_i\}}
        \,\omega^a_i(\dd u,\dd z)
\]
and the potential service process
\[
    S_i(t)
    :=
    \int_{(0,t]}\int_{\mathbb{R}^+}
        \1_{\{
            u\leq z^d_i(z^-)\mu_i^{M_\infty(\omega),0}(z^-,\omega)
        \}}
        \,\omega^d_{i}(\dd u,\dd z).
\]

Since the number of actual departures is bounded above by the number of
potential departures, the stationary Loynes' equation gives
\[
    M_{\infty,i}(\Theta_t\omega)
    \geq
    M_{\infty,i}(\omega)+A_i(t)-S_i(t).
\]
Dividing by $t$ yields
\[
    \frac{M_{\infty,i}(\Theta_t\omega)}{t}
    \geq
    \frac{M_{\infty,i}(\omega)}{t}
    +
    \frac{A_i(t)}{t}
    -
    \frac{S_i(t)}{t}.
\]

There exists an invariant set $\Omega_2\subseteq\Omega_1$ such that
\[
    \mathbb{P}(\Omega_2)=1
\]
and, for every $\omega\in\Omega_2$, all the following convergences hold.

Write
\[
    S_i(t)
    =
    \widetilde{M}_i(t)
    +
    \int_0^t
        z^d_i(z)\mu_i^{M_\infty(\omega),0}(z,\omega)
        \,\dd z,
\]
where
\begin{align}
    \widetilde{M}_i(t)
    &:=
    \int_{(0,t]}\int_{\mathbb{R}^+}
        \1_{\{
            u\leq z^d_i(z^-)\mu_i^{M_\infty(\omega),0}(z^-,\omega)
        \}}
        \bigl(
            \omega^d_{i}(\dd u,\dd z)-\dd u\,\dd z
        \bigr).
\end{align}

Its predictable quadratic variation satisfies
\[
    \langle\widetilde{M}_i\rangle_t
    =
    \int_0^t
        z_i^d(z^-)\mu_i^{M_\infty(\omega),0}(z,\omega)
        \,\dd z
    \leq
    \overline{\mu} t.
\]
The strong law for locally square-integrable martingales (see Appendix) therefore gives
\[
    \frac{\widetilde{M}_i(t)}{t}
    \xrightarrow[t\to\infty]{}
    0
    \qquad\mathbb{P}\text{-almost surely}.
\]

Moreover,
\[
    \mu_i^{M_\infty(\omega),0}(z,\omega)
    =
    \widehat{\mu}_i(\Theta_z\omega),
\]
\[z^d_i(z)=\tilde{\theta}_zz^d_i(0).\]
By Birkhoff's ergodic theorem,
\[
    \frac{1}{t}
    \int_0^t
        z^d_i(z)\mu_i^{M_\infty(\omega),0}(z,\omega)
        \,\dd z
    \xrightarrow[t\to\infty]{}
    \mathbb{E}[z^d_i(0)\widehat{\mu}_i]
    \qquad\mathbb{P}\text{-almost surely}.
\]

Consequently,
\[
    \frac{S_i(t)}{t}
    \xrightarrow[t\to\infty]{}
    \mathbb{E}[z^d_i(0)\widehat{\mu}_i]
    \qquad\mathbb{P}\text{-almost surely}.
\]

The same argument gives \[
    \frac{A_i(t)}{t}
    \xrightarrow[t\to\infty]{}
    \lambda_i\mathbb{E}[z^a_i(0)]  \qquad\mathbb{P}\text{-almost surely}.
\]

It follows that
\[
    \liminf_{t\to\infty}
    \frac{M_{\infty,i}(\Theta_t\omega)}{t}
    \geq
    \lambda_i\mathbb{E}[z^a_i(0)]-\mathbb{E}[z^d_i(0)\widehat{\mu}_i]
    \qquad\mathbb{P}\text{-almost surely}.
\]

Suppose by contradiction that
\[
    \lambda_i\mathbb{E}[z^a_i(0)]>\mathbb{E}[z^d_i(0)\widehat{\mu}_i].
\]
Then
\[
    \liminf_{t\to\infty}
    \frac{M_{\infty,i}(\Theta_t\omega)}{t}
    >0
    \qquad\mathbb{P}\text{-almost surely}.
\]

On the other hand, since $M_{\infty,i}<+\infty$ almost surely and
$\mathbb{P}$ is shift invariant, for every $\delta>0$,
\begin{align}
    \mathbb{P}\left(
        \frac{M_{\infty,i}\circ\Theta_t}{t}>\delta
    \right)
    &=
    \mathbb{P}(M_{\infty,i}>t\delta)
    \xrightarrow[t\to\infty]{}
    0.
\end{align}
Thus,
\[
    \frac{M_{\infty,i}\circ\Theta_t}{t}
    \xrightarrow[t\to\infty]{\mathbb{P}}
    0.
\]

This contradicts the strictly positive almost-sure lower limit. Indeed, convergence in probability yields a subsequence that converges almost surely to zero.
Therefore,
\[
    \lambda_i\mathbb{E}[z^a_i(0)]
    \leq
    \mathbb{E}[z^d_i(0)\widehat{\mu}_i].
\]
\end{proof}

\begin{remark}
The previous propositions do not determine whether
$i\in J_\infty(\lambda)$ in the critical case
\[ 
    \lambda_i\mathbb{E}[z^a_i(0)]=\mathbb{E}[z^d_i(0)\widehat{\mu}_i].
\]
The case of equality requires a separate argument, which we
leave for future work.
\end{remark}
\begin{remark}
    Again, it is worth noticing that in most cases, these quantities cannot be computed directly.
Section 5 introduces approximations that make the criterion
easier to use.
\end{remark}

\subsubsection{Loynes' finiteness and marginal tightness}
In this paragraph, we show how the finiteness of the Loynes' variable connects the different notions of stability.

\begin{proposition}[Loynes' finiteness and marginal tightness]
Fix $i\in\{1,\ldots,N\}$. The following assertions are equivalent:
\begin{enumerate}
    \item $M_{\infty,i}<+\infty$ almost surely;
 
    \item \(Q_i^{0,0}(t)\) converges in distribution to
a finite random variable as \(t \to \infty\); 
    \item the family $
        \left\{
            \mathcal{L}(Q_i^{0,0}(t)):t\geq0
        \right\}
$
    is tight in $\N$;

\end{enumerate}
\end{proposition}

\begin{proof}
Suppose $M_{\infty,i}<\infty$ and let f be a
bounded continuous function. \begin{align}
    &\lim\limits_{t \to \infty}\mathbb{E}[f(Q^{0,0}_i(t))]= \lim\limits_{t \to \infty}\mathbb{E}[f(Q^{0,0}_i(t))\circ \Theta_{-t}] \notag\\
    &= \lim\limits_{t \to \infty}\mathbb{E}[f(M_{t,i})] \notag\\
    &=\mathbb{E}[f(M_{\infty,i})]
\end{align}
 where we have used
stationarity and the dominated convergence theorem. This proves $(1) \Rightarrow(2)$.

$(2)\Rightarrow(3)$ is due to Prokhorov's theorem.

Now, assume that
\[
    \left\{
        \mathcal{L}(Q_i^{0,0}(t)):t\geq0
    \right\}
\]
is tight. Then, for every $\varepsilon>0$, there exists $K$ such that
\[
    \sup_{t\geq0}
    \mathbb{P}(M_{t,i}>K)
    =
    \sup_{t\geq0}
    \mathbb{P}(Q_i^{0,0}(t)>K)
    <
    \varepsilon.
\]
Since $M_{t,i}\uparrow M_{\infty,i}$,
\[
    \mathbb{P}(M_{\infty,i}>K)
    =
    \lim_{t\to\infty}
    \mathbb{P}(M_{t,i}>K)
    \leq
    \varepsilon.
\]
Letting $K\to\infty$ gives
\[
    \mathbb{P}(M_{\infty,i}=+\infty)=0.
\]
This proves $(3)\Rightarrow(1)$.

\end{proof}

Our results connect with \cite{Borst_2007}, where stability is defined in terms
of tightness. In the Markovian setting without environmental
modulation, we recover the same threshold in a different form. Our argument starts from the empty state. In the Markovian
setting, irreducibility extends stability to every finite initial state
whenever all queues are stable. Whether the same tightness
criterion holds for arbitrary finite initial states in the general
ergodic setting remains open.

The backward construction yields a minimal stationary solution
$M_\infty$, but does not by itself establish uniqueness or
attraction from other initial conditions. 
It remains open  to identify sufficient conditions for uniqueness and
attraction from other initial states.

\section{Order of instability in the Bipolar Model}\label{sec:order_of_explosion}
We now instantiate our results to the Bipolar Wireless setting present in \Cref{subsec:bipolar-model}.
Let's first work in the setting of \cref{eq:generator}.
Fix the number of queues \(N\) and their spatial configuration \(\psi\).
Since the queues are no longer statistically identical, a natural question
arises: for a given arrival rate \(\lambda\), which queues are stable, in the
sense of Definition~2.7 applied to their respective congestion processes?

In \cite{sarotte2026interferencequeueingnetworksreplica}, we showed that
stability is governed by \(\mu^*\), the service rate under worst-case
interference. In the symmetric setting, this quantity is the same for all
queues. In the present geometric setting, however, each queue \(i\) has its
own worst-case service rate, denoted by \(\mu_i^*\).

Although the geometry breaks the rotational invariance in distribution of
the system, the monotonicity property established in
\cite{sarotte2026interferencequeueingnetworksreplica} remains valid.
Consequently, if
\[
\lambda < \mu_i^*,
\]
then queue \(i\) is stable. This follows by stochastic domination by the
corresponding full-buffer system; see
\cite{sarotte2026interferencequeueingnetworksreplica} for a detailed proof.

It is therefore tempting to conjecture that the family
$(\mu_i^*)_{i\in\{1,\ldots,N\}}$
fully characterizes the stability region. More precisely, one might expect
that, for a fixed \(\lambda\), every queue satisfying \(\mu_i^*>\lambda\) is
stable, whereas every queue satisfying \(\mu_i^*<\lambda\) is unstable.

This would imply the intuitive statement that, as \(\lambda\) increases from
\(0\), a queue with a smaller worst-case service rate becomes unstable before
a queue with a larger worst-case service rate. Equivalently, as \(\lambda\)
decreases from infinity, a queue with a smaller worst-case service rate
becomes stable later. However, this conjecture turns out to be false.

One may then formulate a weaker conjecture. Even if the stability thresholds
do not coincide exactly with the values \(\mu_i^*\), one could expect the
order in which the queues become unstable to agree with the increasing order
of their worst-case service rates. In other words, the queue with the
\(k\)-th smallest value of \(\mu_i^*\) would be the \(k\)-th queue to become
unstable as \(\lambda\) increases.

Perhaps surprisingly, this weaker statement is also false, as we show in the
following sections. The full-buffer model sufficed to describe stability in the
symmetric setting. In the heterogeneous setting, understanding
this phenomenon requires a traffic-aware model.
We first construct a counterexample that does not rely on the general theoretical result shown in \Cref{sec:Stability zone}. Then we use the result of \Cref{sec:Stability zone} to derive another type of counterexample. 
\subsection{Construction of the first counterexample}

\subsubsection{Random walks in the quarter plane and the two-queue case}

Fayolle et al.~\cite{fayolle2017random} established necessary and sufficient
conditions for the positive recurrence of random walks in the quarter plane
with boundary-dependent transition probabilities.

In the two-queue setting, the embedded jump chain of our queueing system can
be represented as such a random walk. Moreover, since the transition rates
are bounded, positive recurrence of the embedded chain is equivalent to
positive recurrence of the original continuous-time Markov chain.

We recall the general result of ~\cite{fayolle2017random} in the appendix. Applying their condition to the two dimensional queue length process with common arrival intensity $\lambda$, best service rate $\mu^{**}_1$ and $\mu^{**}_2$ and worst service rate $\mu^{*}_1$ and $\mu^{*}_2$ gives the following conditions for positive recurrence: 

\begin{theorem}
The two-dimensional queue-length process is positive recurrent if and only if
at least one of the following three sets of conditions is satisfied:
\begin{enumerate}
    \item
    $\lambda < \mu_1^*$,
    $\lambda < \mu_2^*$,
    $\lambda < \frac{\mu_2^*\mu_1^{**}}
                    {\mu_1^{**} - \mu_1^* + \mu_2^*}$,
    and
    $\lambda < \frac{\mu_1^*\mu_2^{**}}
                    {\mu_2^{**} - \mu_2^* + \mu_1^*}$.

    \item
    $\lambda < \mu_1^*$,
    $\lambda \geq \mu_2^*$,
    and
    $\lambda < \frac{\mu_1^*\mu_2^{**}}
                    {\mu_2^{**} - \mu_2^* + \mu_1^*}$.

    \item
    $\lambda \geq \mu_1^*$,
    $\lambda < \mu_2^*$,
    and
    $\lambda < \frac{\mu_2^*\mu_1^{**}}
                    {\mu_1^{**} - \mu_1^* + \mu_2^*}$.
\end{enumerate}
\end{theorem}

\begin{remark}
The positive recurrence conditions admit a natural geometric
interpretation in terms of the drift in the interior of the quadrant
and the effective drift along its boundary axes.

In the second case, the first coordinate has a strictly negative
interior drift, whereas the second has a nonnegative interior drift.
The process is therefore driven towards the boundary where queue~1
is empty and queue~2 remains occupied. The remaining inequality
ensures that the effective drift along this boundary is directed
towards the origin. Here, the effective drift accounts for both
the time spent on the boundary and excursions into the interior.

The third case is symmetric, with the roles of the two queues
interchanged.

In the first case, both coordinates have strictly negative interior
drifts, so the process is driven towards the boundary of the quadrant.
However, this alone does not guarantee positive recurrence: the
dynamics near either boundary axis may still allow the process to
escape to infinity. The two additional inequalities ensure that
the effective drift along each axis is directed towards the origin.
\end{remark}

\subsubsection{Stochastic bounds}

Fix a spatial configuration \(\psi\), and relabel the queues in increasing
order of their worst-case service rates:
\[
\mu_1^*\leq\mu_2^*\leq\cdots\leq\mu_N^*.
\]
Thus, queue \(1\) is the queue with the smallest worst-case service rate.

Our objective is to construct a configuration for which a queue with a larger
worst-case service rate becomes unstable before queue \(1\). Such a
configuration would contradict the conjecture that the order of instability
is determined by the increasing order of the \(\mu_i^*\).

The argument proceeds in two steps:

\begin{enumerate}
    \item We construct a stochastic upper bound for queue \(1\) and identify
    a range of arrival rates for which this upper bound is stable.

    \item We construct a stochastic lower bound for queue \(2\) and identify
    a range of arrival rates for which this lower bound is unstable.
\end{enumerate}

If these two ranges have a nonempty intersection, then there exists an
arrival rate \(\lambda\) for which queue \(1\) is stable while queue \(2\) is
unstable. This contradicts the conjectured ordering.

\paragraph{A stochastic lower bound for queue \(2\)}

We begin with the simpler construction. Fix \(j\neq 2\), and extract queues
\(j\) and \(2\) from the original system. In the extracted system, these two
queues interact with each other but experience no interference from any of
the remaining queues.

Denote the queue-length process of this system by
\[
Q_L=(q_{j,L},q_{2,L}).
\]
The system can be coupled with the original process so that
\[
(q_{j,L}(t),q_{2,L}(t))
\leq
(q_j(t),q_2(t))
\]
componentwise for every \(t\geq 0\).

Its service rates are
\[
\begin{cases}
\displaystyle
\mu_{j,L}(t)
=
B\log_2\left(
1+
\frac{1}
     {1+\mathbf{1}_{\{q_{2,L}(t)>0\}}l(d(j,2))}
\right),\\[4mm]
\displaystyle
\mu_{2,L}(t)
=
B\log_2\left(
1+
\frac{1}
     {1+\mathbf{1}_{\{q_{j,L}(t)>0\}}l(d(j,2))}
\right).
\end{cases}
\]

The worst-case service rate is the same for both queues and is given by
\[
\mu_L^*(j)
=
B\log_2\left(
1+
\frac{1}{1+l(d(j,2))}
\right).
\]

We choose \(j\) so as to minimize this quantity and define
\[
C
=
\min_{j\neq 2}
B\log_2\left(
1+
\frac{1}{1+l(d(j,2))}
\right).
\]

The extracted system is symmetric. Consequently, for $\lambda>C,$ it is unstable. Since \(Q_L\) is a componentwise stochastic lower bound for
the corresponding queues in the original system, instability of its second
component implies instability of queue \(2\) in the original system.

\paragraph{A stochastic upper bound for queue \(1\)}

We now construct a stochastic upper bound for queue \(1\). For each
\(j\neq 1\), consider a two-queue system containing queues \(1\) and \(j\).
The remaining queues are replaced by permanently backlogged interferers
located at their original positions.

Denote the resulting process by
\[
\widetilde{Q}^{(j)}
=
\bigl(\widetilde q_1^{(j)},\widetilde q_j^{(j)}\bigr).
\]

For queue \(1\), the service rate is
\[
\widetilde{\mu}_1^{(j)}(t)
=
B\log_2\left(
1+
\frac{1}{
1+
\displaystyle\sum_{k\in\psi\setminus\{1,j\}}l(d(1,k))
+
\mathbf{1}_{\{\widetilde q_j^{(j)}(t)>0\}}l(d(1,j))
}
\right).
\]

Its worst-case service rate is
\[
\widetilde{\mu}_1^*
=
B\log_2\left(
1+
\frac{1}{
1+\displaystyle\sum_{k\in\psi\setminus\{1\}}l(d(1,k))
}
\right)
=
\mu_1^*,
\]
whereas its service rate when queue \(j\) is empty is
\[
\widetilde{\mu}_1^{**,j}
=
B\log_2\left(
1+
\frac{1}{
1+\displaystyle\sum_{k\in\psi\setminus\{1,j\}}l(d(1,k))
}
\right).
\]

Similarly, the service rate of queue \(j\) is
\[
\widetilde{\mu}_j^{(1)}(t)
=
B\log_2\left(
1+
\frac{1}{
1+
\displaystyle\sum_{k\in\psi\setminus\{1,j\}}l(d(j,k))
+
\mathbf{1}_{\{\widetilde q_1^{(j)}(t)>0\}}l(d(1,j))
}
\right).
\]

Its worst-case service rate is
\[
\widetilde{\mu}_j^*
=
B\log_2\left(
1+
\frac{1}{
1+\displaystyle\sum_{k\in\psi\setminus\{j\}}l(d(j,k))
}
\right)
=
\mu_j^*,
\]
and its service rate when queue \(1\) is empty is
\[
\widetilde{\mu}_j^{**,1}
=
B\log_2\left(
1+
\frac{1}{
1+\displaystyle\sum_{k\in\psi\setminus\{1,j\}}l(d(j,k))
}
\right).
\]

Since all the queues removed from the original system are assumed to be
permanently backlogged, \(\widetilde{Q}^{(j)}\) provides a componentwise
stochastic upper bound for the pair \((q_1,q_j)\).

For a fixed \(j\neq 1\), the two-queue stability criterion established above
shows that queue \(1\) in the upper-bounding system is stable whenever
\[
\mu_1^*
<
\lambda
<
A_j,
\]
where
\[
A_j
=
\min\left\{
\mu_j^*,
\frac{
\mu_j^*\widetilde{\mu}_1^{**,j}
}{
\mu_j^*-\mu_1^*+\widetilde{\mu}_1^{**,j}
}
\right\}.
\]

We then define
\[
A
=
\max_{j\neq 1} A_j
=
\max_{j\neq 1}
\min\left\{
\mu_j^*,
\frac{
\mu_j^*\widetilde{\mu}_1^{**,j}
}{
\mu_j^*-\mu_1^*+\widetilde{\mu}_1^{**,j}
}
\right\}.
\]

Thus, if
\[
\mu_1^*<\lambda<A,
\]
there exists at least one index \(j\neq 1\) such that the corresponding
upper-bounding system \(\widetilde{Q}^{(j)}\) is positive recurrent by the third conditions of \cite{fayolle2017random} that we adapt from Theorem 4.1 to our case.
Consequently, queue \(1\) in the original system is stable by stochastic
domination.

Note that \(\widetilde{Q}^{(j)}\) is itself a Markov chain, whereas the
two-dimensional projection \((q_1(t),q_j(t))\) of the original process need
not be Markovian.

\paragraph{Combining the stochastic bounds}

Recall that the stochastic lower-bound construction yields
\[
C
=
\min_{j\neq 2}
B\log_2\left(
1+
\frac{1}{1+l(d(j,2))}
\right).
\]

For every
$\lambda>C,$ the lower-bounding system associated with queue \(2\) is unstable. This
implies that queue \(2\) is unstable in the original system.

On the other hand, the upper-bound construction shows that queue \(1\) is
stable whenever
\[
\mu_1^*<\lambda<A.
\]

Therefore, to obtain an arrival rate for which queue \(1\) is stable while
queue \(2\) is unstable, it is sufficient that
\[
\max\{C,\mu_1^*\}<A.
\]

Under this condition, the interval
\[
\mathcal{I}
=
\bigl(\max\{C,\mu_1^*\},A\bigr)
\]
is nonempty. For every
$\lambda\in\mathcal{I}$, queue \(1\), which has the smallest worst-case service rate, is stable,
whereas queue \(2\), which has the second smallest worst-case service rate,
is unstable. This contradicts the conjecture that the queues become unstable
in increasing order of their worst-case service rates.

\paragraph{Numerical search for a counterexample}

We search for a spatial configuration \(\psi\) satisfying
\[
\max\{C,\mu_1^*\}<A.
\]

For such a configuration, one may choose
\[
\lambda
\in
\bigl(\max\{C,\mu_1^*\},A\bigr),
\]
which guarantees, through the stochastic bounds given above, that queue \(1\) is
stable while queue \(2\) is unstable.

To find such a configuration, we sample \(N\) points independently and
uniformly on the considered interval. The procedure stops as soon as a
configuration satisfying
\[
\max\{C,\mu_1^*\}<A
\]
is found and is declared unsuccessful if no such configuration is found
after \(10^5\) trials.

The interference function \(l\), or more generally the path-loss function
\(g\), appears to play a crucial role in the existence of such
counterexamples.

For \(N=3\) and \(N=4\), the numerical procedure did not find any
counterexample within \(10^5\) trials. This observation does not prove that
no counterexample exists for these values of \(N\). Here we display an example with $N=6$.

These configurations do not appear to share an obvious geometric structure.
In particular, they do not systematically exhibit clearly separated
clusters or pairs of extremely close points. The main common feature observed
numerically is that the two smallest worst-case service rates,
\(\mu_1^*\) and \(\mu_2^*\), are relatively close.

We now present one such counterexample. Consider the path-loss function
$l(r)=\frac{1}{r^3}, B=100$, the torus size $T=100$ and the spatial configuration
\[
\psi_c
=
[1.36,
  4.96,
  2.45,
  1.77,
  4.70,
  2.16].
\]

The corresponding worst-case service rates, listed according to the original
ordering of the points in \(\psi_c\), are
\[
\mu^*
=
[7.76,
2.39,
3.20,
3.87,
2.38,
2.36].
\]

Thus, the queue located at \(2.16\) has the smallest worst-case service
rate,
\[
\mu_1^*=2.36,
\]
whereas the queue located at \(4.707\) has the second smallest worst-case
service rate,
\[
\mu_2^*=2.38.
\]

For this configuration, the stochastic bounds yield approximately
\[
A=2.84,
\qquad
C=2.39
\]
In particular,
\[
\max\{C,\mu_1^*\}
=
\max\{2.39,2.36\}
<2.84=A
\]

The admissible interval is therefore
\[
\mathcal{I}=(2.39,2.84).
\]
We may choose, for example,
\[
\lambda=2.6.
\]

At this arrival rate, the stochastic upper bound implies that the queue with
the smallest worst-case service rate is stable, whereas the stochastic lower
bound implies that the queue with the second smallest worst-case service rate
is unstable. This contradicts the conjecture that queues become unstable in
increasing order of their worst-case service rates.

\begin{figure}[H]
    \centering

    \begin{subfigure}{0.48\textwidth}
        \centering
        \includegraphics[width=\textwidth]{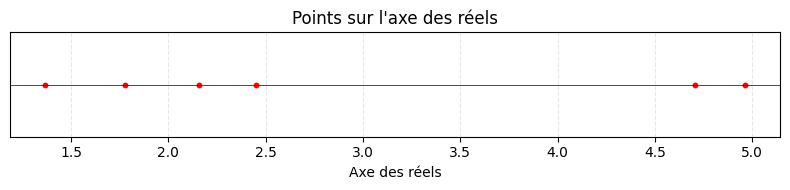}
        \caption{Configuration \(\psi_c\) exhibiting a reversal of the ordering by worst-case service rates.}
        \label{fig:counterexample_configuration}
    \end{subfigure}
    \hfill
    \begin{subfigure}{0.48\textwidth}
        \centering
        \includegraphics[width=\textwidth]{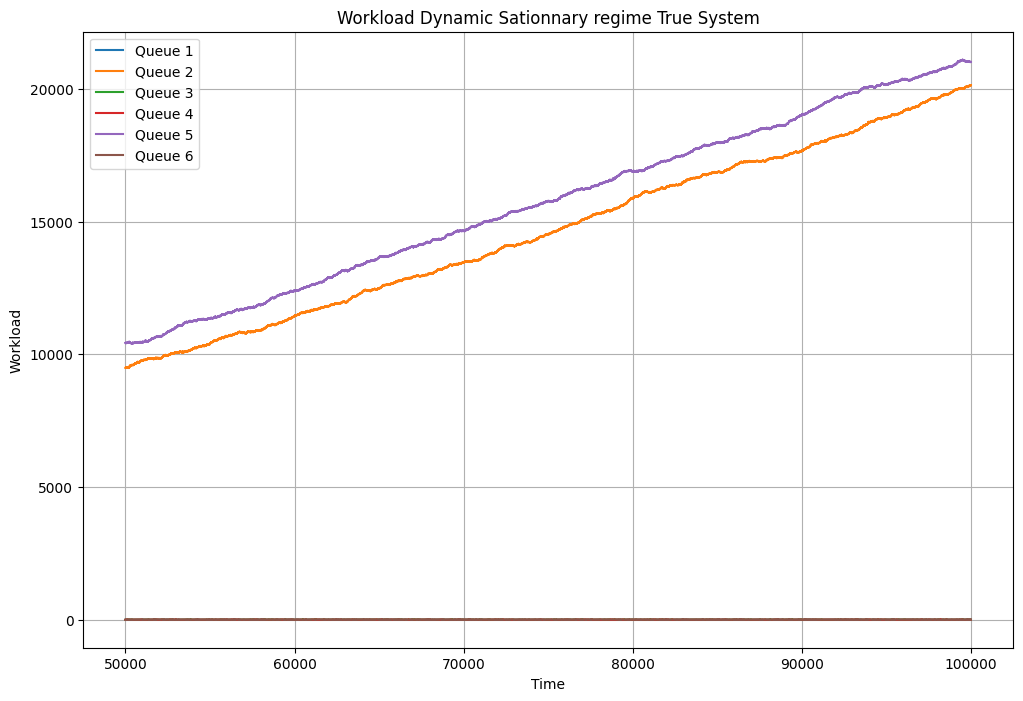}
        \caption{Queue-length evolution in the original system.}
        \label{fig:counterexample_workloads}
    \end{subfigure}

    \caption{ Numerical illustration of the
counterexample to the ordering by worst-case service rates.}
    \label{fig:counterexample_conjecture}
\end{figure}

The numerical simulations are consistent with the theoretical stochastic
bounds. In this example, we also observe numerically that the queue with the
third smallest worst-case service rate becomes unstable before the queue with
the smallest worst-case service rate.

This counterexample leads to the following questions:
\begin{itemize}
    \item Is there an alternative criterion that determines the order in
    which queues become unstable?

    \item Can one identify sufficient conditions on the spatial configuration
    \(\psi\) and the interference function \(g\) under which the ordering
    induced by the worst-case service rates \(\mu_i^*\) remains valid?
\end{itemize}

\subsection{Construction of the second counterexample}

One can remark that, in Section 3,  we recover the result of \cite{Borst_2007} in the Markovian setting, i.e., with environment being constant equal to $1$. Indeed, our quantities $\mathbb{E}[\widehat{\mu}_i](\lambda)$ correspond to their average service rates under the stationary distribution of the birth-and-death process in which the unstable queues are kept saturated, while the stable queues are allowed to evolve. Here, the notation $\mathbb{E}[\widehat{\mu}_i](\lambda)$ implicitly encodes the sets of stable and unstable queues at level $\lambda$. The difficulty is that both the birth-and-death representation and the Loynes' construction yield stability thresholds expressed in terms of the generally unknown, or at least not directly accessible, quantities $\mathbb{E}[\widehat{\mu}_i](\lambda)$. 

Recall that the multitype, state-dependent birth-and-death process can be viewed as a random walk in the orthant with boundary-dependent transition rates. This representation is useful from a structural point of view. However, if one wants to implement the procedure in practice, the most direct approach currently consists in using Monte Carlo simulations of the different reduced birth-and-death processes arising at each step in order to estimate $\mathbb{E}[\widehat{\mu}_i](\lambda)$ and determine the order in which the queues become stable. We will later introduce a heuristic that makes it possible to avoid a large part of this computational cost.

We now describe more precisely the construction of the permutation giving the order of stabilization. To define this order, we vary a single load parameter $\lambda$. Either we take $\lambda_i=\lambda$ for all $i$ or we take $\lambda_i=C_i\lambda$. As $\lambda$ decreases from infinity to zero, queues become stable. As
$\lambda$ increases from zero, they lose stability. We break ties by increasing queue index. For simplicity, we
consider the Markovian setting with a common arrival rate. Define
\begin{itemize}
    \item
    \[
    \lambda_i
    :=
    \sup\left\{
        \lambda\in\mathbb{R}_+:
        \lambda\leq\mathbb{E}[\widehat{\mu}_i](\lambda)
    \right\}.
    \]

    \item
    \[
    I_1
    :=
    \left\{
        i\in\{1,\ldots,N\}:
        \lambda_i
        =
        \max_{j\in\{1,\ldots,N\}}\lambda_j
    \right\}.
    \]

    \item Writing the elements of $I_1$ in increasing order as
    \[
    i_{1,1}<\cdots<i_{1,|I_1|},
    \]
    we set
    \[
    \sigma^{-1}(r):=i_{1,r},
    \qquad 1\leq r\leq |I_1|.
    \]

    \item For $k\geq2$, let
    \[
    S_{k-1}:=\bigcup_{\ell=1}^{k-1}I_\ell
    \]
    and define
    \[
    I_k
    :=
    \left\{
        i\in\{1,\ldots,N\}\setminus S_{k-1}:
        \lambda_i
        =
        \max_{j\in\{1,\ldots,N\}\setminus S_{k-1}}\lambda_j
    \right\}.
    \]

    \item Writing
    \[
    I_k=\{i_{k,1}<\cdots<i_{k,|I_k|}\},
    \]
    we set
    \[
    \sigma^{-1}\left(
        \sum_{\ell=1}^{k-1}|I_\ell|+r
    \right)
    :=
    i_{k,r},
    \qquad 1\leq r\leq |I_k|.
    \]
\end{itemize}
For each fixed $\lambda$, the Loynes' construction directly defines $\mathbb{E}[\widehat{\mu}_i](\lambda)$, which implicitly accounts for the stability status of all queues. The stabilization order $\sigma$ is then recovered from the associated thresholds.

Let us now describe the different scenarios that may arise from this procedure. The simplest case is when $|I_k|=1$ for every $k$. In this case, the queues become stable sequentially, one by one, with a nonempty interval between two consecutive changes in the behavior of the system.

When there exists some $k$ such that $|I_k|>1$, this may result from two different phenomena. The first is a hidden symmetry in the system, meaning that two or more queues experience the same environment in distribution. We already encountered this phenomenon in the study of the symmetric case; see \cite{sarotte2026interferencequeueingnetworksreplica}. Note that it is easy to see that when the points are sampled independently and uniformly on
the torus, the resulting configuration almost surely has no
hidden symmetry.

The second, more intricate phenomenon could result from a discontinuity at a stability boundary. More precisely, there could exist two queues $i$ and $j$ such that
\[
\lambda_i=\lambda_j,
\qquad
\lambda_i=\mathbb{E}[\widehat{\mu}_i](\lambda_i),
\]
while
\[
\lim_{\lambda\to\lambda_i^+}
\mathbb{E}[\widehat{\mu}_j](\lambda)
<
\lambda_i.
\]

\begin{conjecture}
In the homogeneous Markovian setting $\mathbb{E}[\widehat{\mu}_i
](\lambda) $ is continuous in $\lambda$ for all $i \in [1:N]$.
\end{conjecture}
We are currently unable to provide a rigorous proof of this intuitive property. While continuity within the stability region can be established (see the Appendix), the behavior at the boundary remains a significant technical obstacle.

We can explicitly plot the first step of this procedure. Indeed, when all the queues are busy, the average service rate of each queue is its worst-case rate. Once queue $1$ becomes stable, it behaves as an $M/M/1$ queue, whose stationary distribution is known. We can therefore compute the average service rates of the other queues under this stationary distribution. In particular for $\lambda<\mu^*_1$,
\begin{align}
    \mu_i(Q_1)
    &=
    \mu_i^*\mathbf{1}_{\{Q_1>0\}}
    +
    \mu_i(0,1)\mathbf{1}_{\{Q_1=0\}},\\
    \mathbb{E}[\mu_i(Q_1)]
    &=
    \mu_i^*\frac{\lambda}{\mu_1^*}
    +
    \mu_i(0,1)
    \left(
        1-\frac{\lambda}{\mu_1^*}
    \right).
\end{align}

The possibility of plotting the first step of the procedure allows us to search for a more visual counterexample to the order induced by the $\mu_i^*$, based on a graphical inversion of the ordering induced by the initial values $\mu_i^*$.

\paragraph{A more intuitive counterexample to the hierarchy}

\begin{itemize}
    \item $\psi=[0.894,1.477,1.630,2.820,2.873]$;
    \item Torus size: $T=100$;
    \item OPL1 with $A=1$, $C=1$, and $r_0=0$;
    \item $g$ is the Shannon rate with $B=100$ and $L=1$.
\end{itemize}

\begin{figure}[H]
    \centering

    \begin{subfigure}{0.48\textwidth}
        \centering
        \includegraphics[width=\linewidth]
        {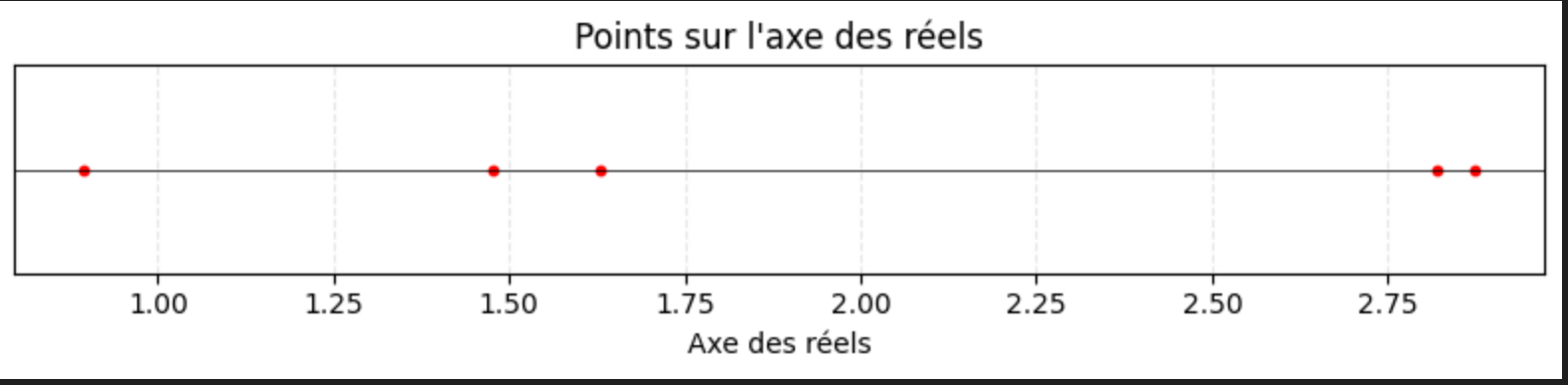}
        \caption{Counterexample configuration}
    \end{subfigure}

    \par\medskip

    \begin{subfigure}[t]{0.48\textwidth}
        \centering
        \includegraphics[width=\linewidth]
        {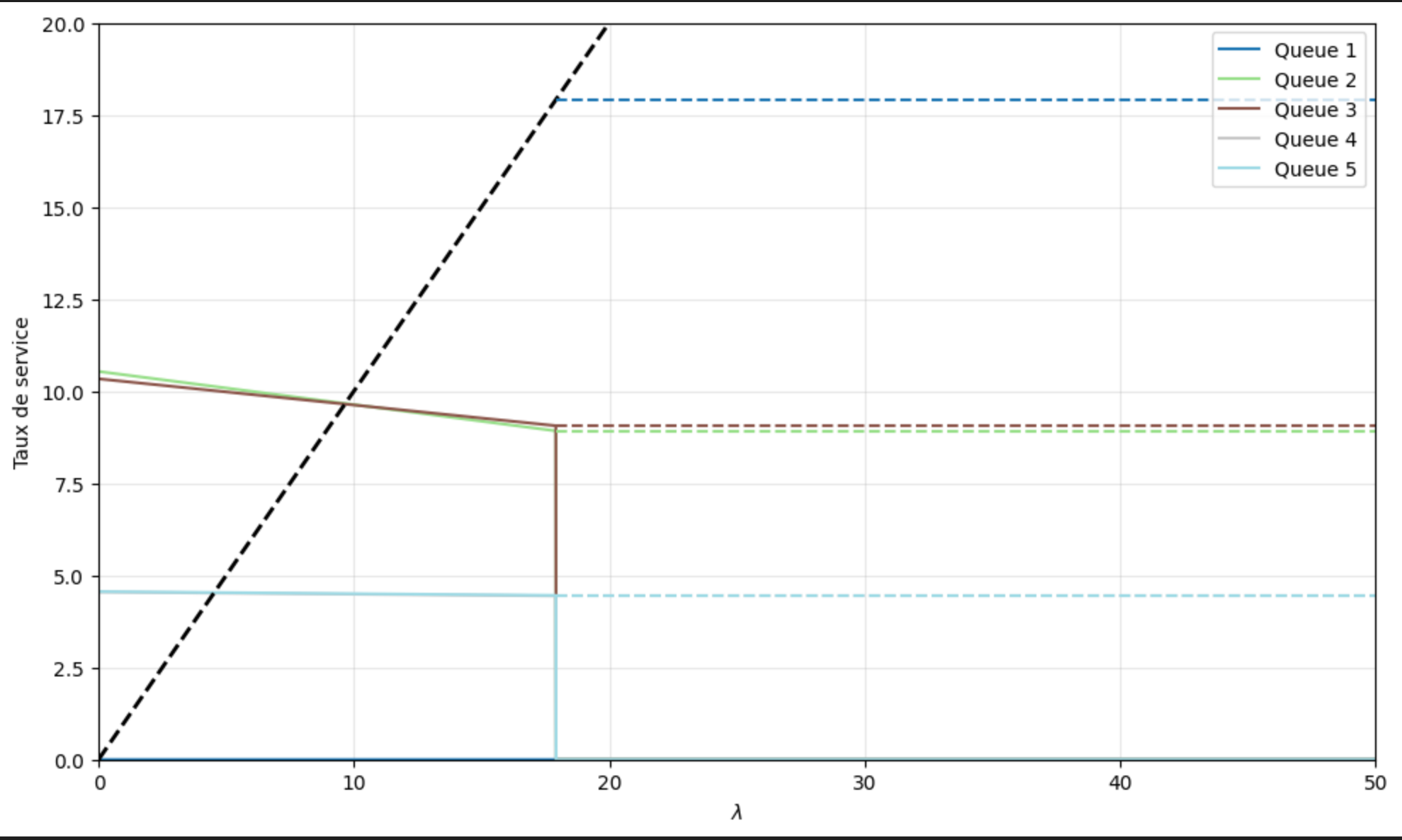}
        \caption{Graphical resolution}
    \end{subfigure}
    \hfill
    \begin{subfigure}[t]{0.48\textwidth}
        \centering
        \includegraphics[width=\linewidth]
        {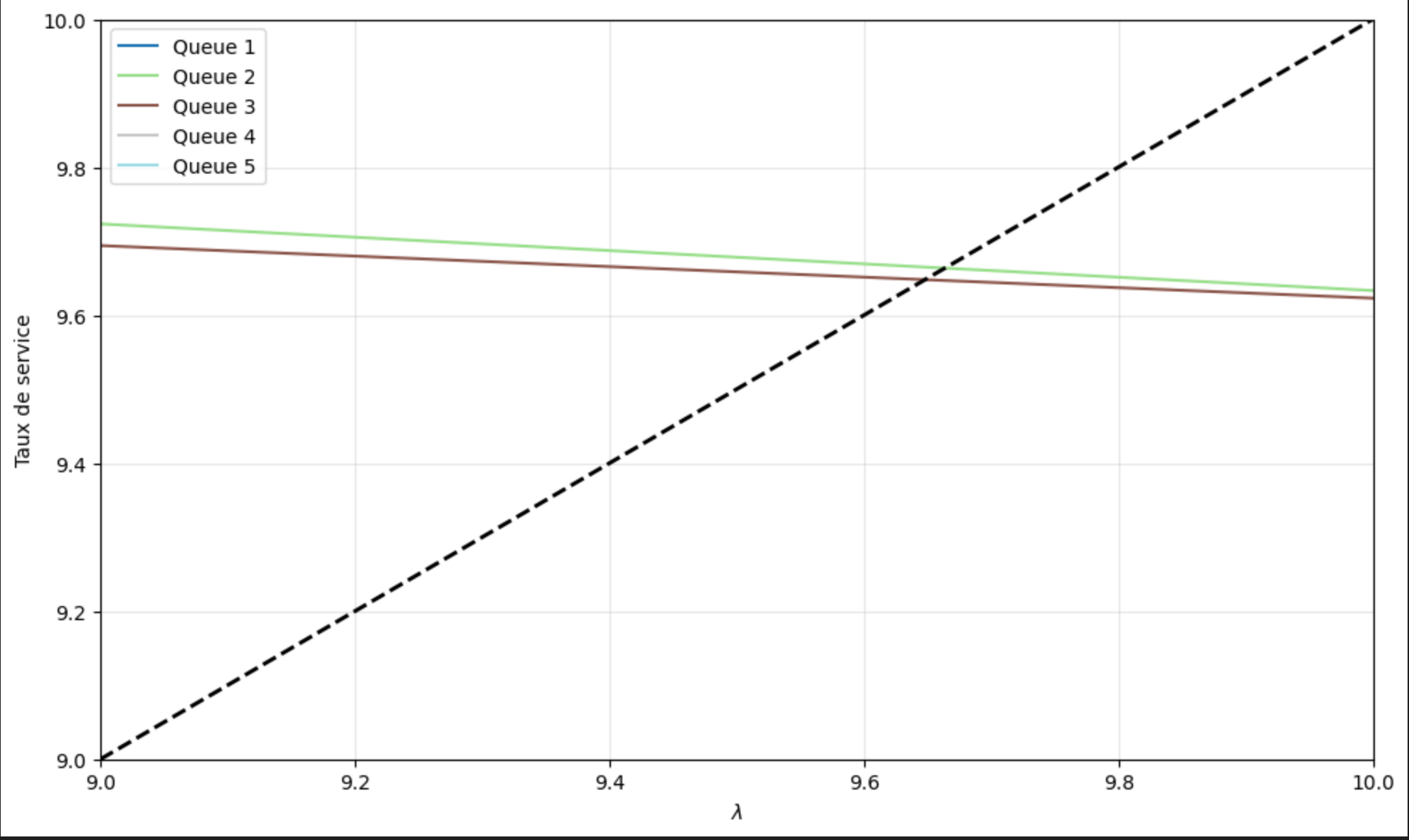}
        \caption{Zoomed-in graphical resolution}
    \end{subfigure}

    \caption{Counterexample to the hierarchy induced by the rates $\mu_i^*$}
    \label{fig:comparaison_figures_part2}
\end{figure}

We observe that queue $3$ has the second-largest service rate under the worst-case conditions. However, the stabilization of queue $1$ benefits some of the remaining
queues more than it benefits queue $3$. Consequently, the ordering based solely on the initial worst-case rates $\mu_i^*$ is not preserved after the first stabilization step.

\begin{remark}
   The right-hand side of (46) depends continuously on the queue
positions. Thus, when the positions are sampled independently
and uniformly on the torus, this reversal occurs with positive
probability.
\end{remark}

\section{Mean-field approximations}\label{sec:mean-field}

\subsection{Mean-Field 1: Deterministic Configuration}

For clarity, we again consider the simplest setting of
\Cref{eq:generator}, with a common arrival rate and both modulation processes identically equal to one. The same approach
also applies to heterogeneous arrival rates and an external environment.

Following \cite{sarotte2026interferencequeueingnetworksreplica}, we
introduce a simplified version of the original system by replacing
the indicators $\mathbf{1}_{\{q_i(t) > 0\}}$ with the corresponding
probabilities that the queues are busy. This replacement introduces
a McKean--Vlasov nonlinearity. Here, we do not investigate the
well-posedness of the resulting system; rather, we use it as an
approximation in the stationary regime. We refer to
\cite{sarotte2026interferencequeueingnetworksreplica} for a rigorous
analysis of the McKean--Vlasov system.

Replacing the indicators with busy probabilities yields the following
departure rates:
\begin{align}
    \widetilde{\mu}_i
    &=
    B \log_2\left(
        1 + \frac{1}{
            1 + \sum_{j \in \psi/\{i\}} x_j l(d(i,j))
        }
    \right).
    \label{eq:departure_mf1}
\end{align}
Here, the $x_j$ solve the fixed-point equation \Cref{eq:fp_1},
which follows from the balance equations. Note that, in contrast with \cite{sarotte2026interferencequeueingnetworksreplica}, the subscript $i$
in $\widetilde{\mu}_i$ is now necessary: the stationary busy
probabilities $\mathbb{P}(q_i > 0)$ may differ across queues, since the
system is no longer translation invariant.

As in the setting without geometry, the limiting system
consists of N independent M/M/1 queues, now with
queue-specific parameters. To formulate the fixed-point condition
defining this system, introduce the following maps:
\begin{enumerate}
    \item For each $i \in \psi$,
    \begin{align*}
        f_i : (x_1,\ldots,x_{N-1})
        \longmapsto
        \frac{\lambda}{
            B \log_2\left(
                1 + \frac{1}{
                    1 + \sum_{j \in \psi/\{i\}} x_j l(d(i,j))
                }
            \right)
        } \wedge 1.
    \end{align*}

    \item Define
    \begin{align*}
        F : (x_1,\ldots,x_N)
        \longmapsto
        \left(
            f_1\bigl((x_j)_{j \in \psi \setminus \{1\}}\bigr),
            \ldots,
            f_N\bigl((x_j)_{j \in \psi \setminus \{N\}}\bigr)
        \right).
    \end{align*}
\end{enumerate}
The required fixed-point condition is
\begin{align}
    \exists\, (x_1,\ldots,x_N) \in \mathbb{R}_+^N,
    \qquad
    F(x_1,\ldots,x_N) = (x_1,\ldots,x_N).
    \label{eq:fp_1}
\end{align}
Note that if a coordinate of the fixed point equals $1$, stable and
unstable queues coexist within the limiting approximation system.

\paragraph{Existence and uniqueness.}

\begin{proposition}[Existence]
    The fixed-point \Cref{eq:fp_1} admits a solution.
    Indeed, $F$ is a continuous map from $[0,1]^N$ into itself,
    and $[0,1]^N$ is convex and compact. The result therefore
    follows from Brouwer's fixed-point theorem.
\end{proposition}

\begin{theorem}
    If
    \[
        \frac{\lambda}{B}
        \frac{1}{2\log(2)}
        \max_{i=1,\ldots,N} \xi_i^N < 1,
    \]
    then the fixed-point equation \Cref{eq:fp_1} admits a unique
    solution.
\end{theorem}

\begin{proof}
    Let $x = (x_1,\ldots,x_N)$ and
    $x' = (x'_1,\ldots,x'_N)$. Writing $f_i(x)$ as shorthand
    for $f_i((x_j)_{j \in \psi \setminus \{i\}})$, we obtain
    \begin{align}
        |f_i(x) - f_i(x')|
        &\leq
        \frac{\lambda \log(2)}{B}
        \left|
            \frac{1}{
                \log\left(
                    1 + \frac{1}{
                        1 + \sum_{j \neq i} x_j l(d(i,j))
                    }
                \right)
            }
            -
            \frac{1}{
                \log\left(
                    1 + \frac{1}{
                        1 + \sum_{j \neq i} x'_j l(d(i,j))
                    }
                \right)
            }
        \right|
        \notag\\
        &\leq
        \frac{\lambda \log(2)}{2B\log^2(2)}
        \sum_{j \neq i} l(d(i,j)) |x_j - x'_j|.
    \end{align}
    Hence,
    \begin{align}
        \|F(x) - F(x')\|_\infty
        &\leq
        \frac{\lambda}{2B\log(2)}
        \max_{i=1,\ldots,N} \xi_i^N
        \|x - x'\|_\infty.
    \end{align}
    Therefore, if
    \[
        \frac{\lambda}{B}
        \frac{1}{2\log(2)}
        \max_{i=1,\ldots,N} \xi_i^N < 1,
    \]
    then $F$ is a contraction with respect to the supremum norm.
    Banach's fixed-point theorem therefore yields a unique fixed
    point.

    The first inequality follows from the fact that
    $u \mapsto \min\{u,1\}$ is $1$-Lipschitz. For the second
    inequality, we use the triangle inequality and the fact that
    the function
    \[
        h : u \longmapsto
        \frac{1}{\log\left(1 + \frac{1}{1 + u}\right)}
    \]
    is continuously differentiable on $[0,\infty)$ with bounded
    derivative. It is therefore $L$-Lipschitz, with
    \[
        L = \sup_{u \geq 0} h'(u)
        = \frac{1}{2\log^2(2)}.
    \]
\end{proof}

\paragraph{Remark.}
This sufficient condition does not appear to correspond to a natural
quantity associated with the original system. This contrasts with
the homogeneous case, in which the region where the Mean-Field 1
approximation is well defined is equivalent to the stability region.

The Mean-Field 1 approximation replaces \Cref{eq:generator} with
$N$ independent $M/M/1$ queues whose departure rates are given by
\Cref{eq:departure_mf1}, where the $x_j$ solve \Cref{eq:fp_1}.
Thus, the difficulty of accounting for the spatial and temporal
correlations in the original system is transferred to solving
a fixed-point equation.

\subsection{Mean-Field 2: Deterministic Configuration}

Following the reasoning in
\cite{sarotte2026interferencequeueingnetworksreplica}, we consider a second approximation in which potential
departures are thinned using independent Bernoulli
marks. In the Markov simplified setting the system is defined in the following way.   

\begin{align}
     Q^p_i(t)
    &=
    Q^p_i(0)
    +
    \int_0^t
    \int_{\mathbb{R}_+}
    \mathbf{1}_{\{
        u\leq \lambda_i
    \}}
    A_i(\mathrm{d}s,\mathrm{d}u)
    \notag\\
    &\quad
    -
    \int_{\{0,1\}^{N-1}}\int_0^t
    \int_{\mathbb{R}_+}
    \mathbf{1}_{\{Q_i(s^-)>0\}}
    \mathbf{1}_{\{
        u\leq 
        \mu_i(\theta)
    \}}
    D^p_i(\mathrm{d}s,\mathrm{d}u,\mathrm d\theta),
    \label{eq:sdeMF2}
\end{align}
with \[
\mu_i(\theta)
=
B\log_2\left(
1+
\frac{1}{1+\sum_{m\neq i}\theta_m l(d(i,m))}
\right).
\] and \(D^p_i\) be a Poisson random measure on $\mathbb R_+\times\mathbb R_+\times\{0,1\}^{N-1}$
with intensity $\mathrm du\,\mathrm dz\nu_p(\mathrm d\theta),$ with \(\nu_p\) is the product measure of \(N-1\) independent Bernoulli
random variables with parameter \(p\).
To choose p, we use the balance equations of the
approximating system. This gives the following fixed-point
equations.:
\begin{align}
    &\forall m \in \{1,\ldots,N\},
    \notag\\
    &p_m
    =
    \min\left\{
        1,\,
        \frac{\lambda}{
            \displaystyle
            \sum_{k \in \{0,1\}^{N-1}}
            \left(
                \prod_{l=1}^{m-1}
                p_l^{k_l}(1-p_l)^{1-k_l}
            \right)
            \left(
                \prod_{l=m+1}^{N}
                p_l^{k_{l-1}}(1-p_l)^{1-k_{l-1}}
            \right)
            v_m^{(k_1,\ldots,k_{N-1})}
        }
    \right\},
    \label{eq:pm}\\
    &\text{where}
    \notag\\
    &v_m^{(k_1,\ldots,k_{N-1})}
    =
    B \log_2\left(
        1 + \frac{1}{
            1
            + \displaystyle\sum_{i=1}^{m-1} k_i l(d(m,i))
            + \displaystyle\sum_{i=m+1}^{N} k_{i-1} l(d(m,i))
        }
    \right).
    \label{eq:fp_2}
\end{align}

\begin{remark}
    We leave the existence and uniqueness of solutions to this
fixed-point system for future work. 
\end{remark}

\subsection{Stationary performance}

We compare the models using the following parameter
values: $B=100,l(x)=\frac{1}{x^3},N=4,\psi= [0.02, 0.37, 1.29, 1.79],T=100$.

\begin{figure}[H]
    \centering
    \begin{subfigure}{0.48\textwidth}
        \centering
        \includegraphics[width=\textwidth]{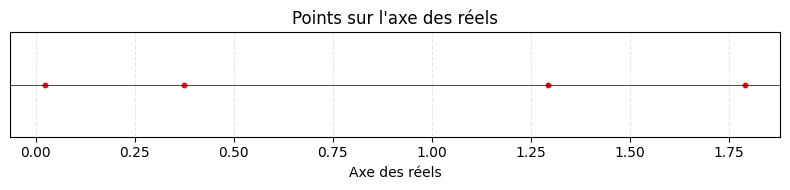}
        \caption{Configuration}
        \label{fig:config}
    \end{subfigure}
    \hfill
    \begin{subfigure}{0.48\textwidth}
        \centering
        \includegraphics[width=\textwidth]{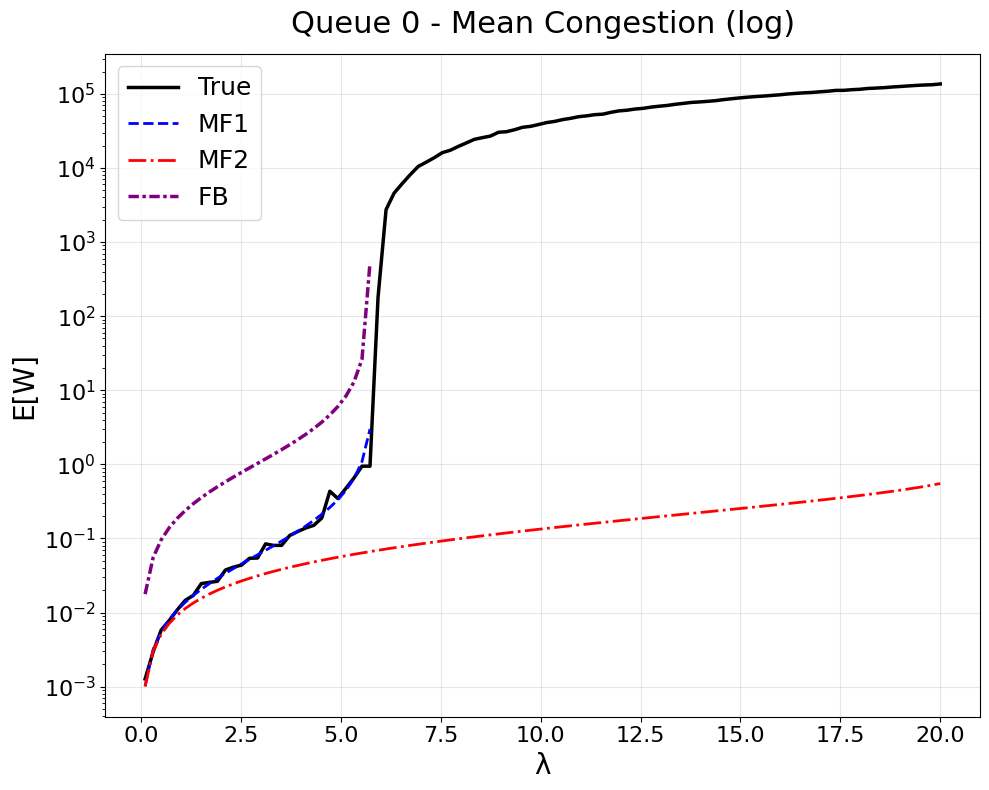}
        \caption{Mean Congestion for queue 1}
        \label{fig:MWQ1}
    \end{subfigure}
    \begin{subfigure}{0.48\textwidth}
        \centering
        \includegraphics[width=\textwidth]{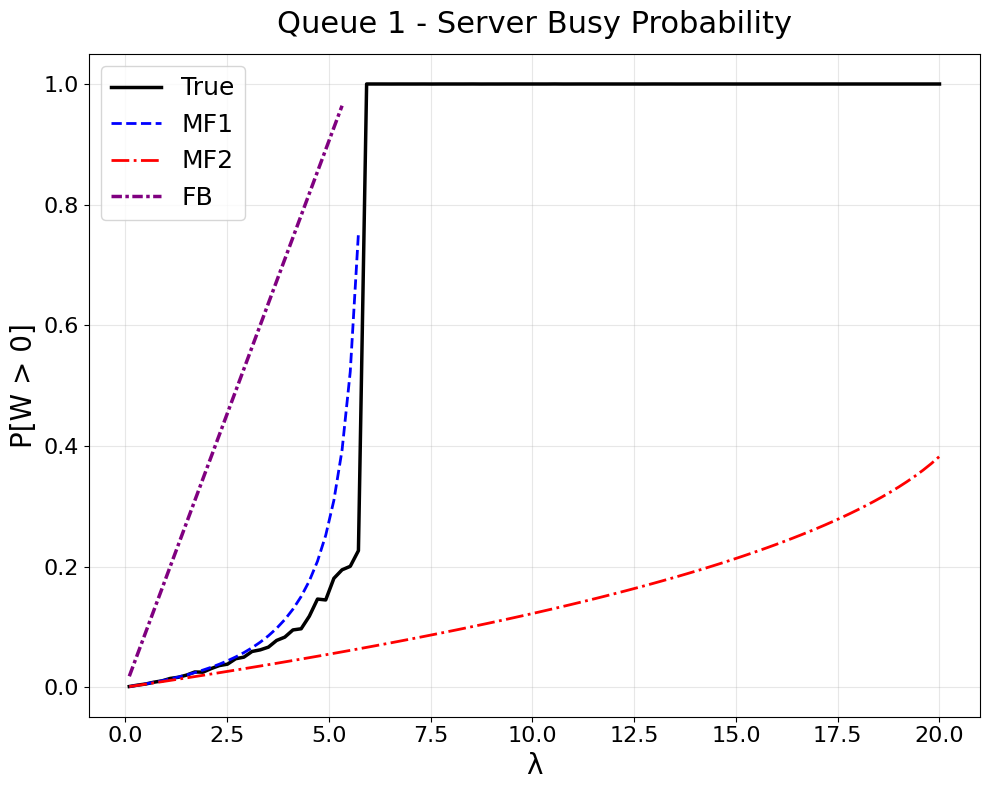}
        \caption{Busy probability for queue 2}
        \label{fig:BPQ1}
    \end{subfigure}
    \begin{subfigure}{0.48\textwidth}
        \centering
        \includegraphics[width=\textwidth]{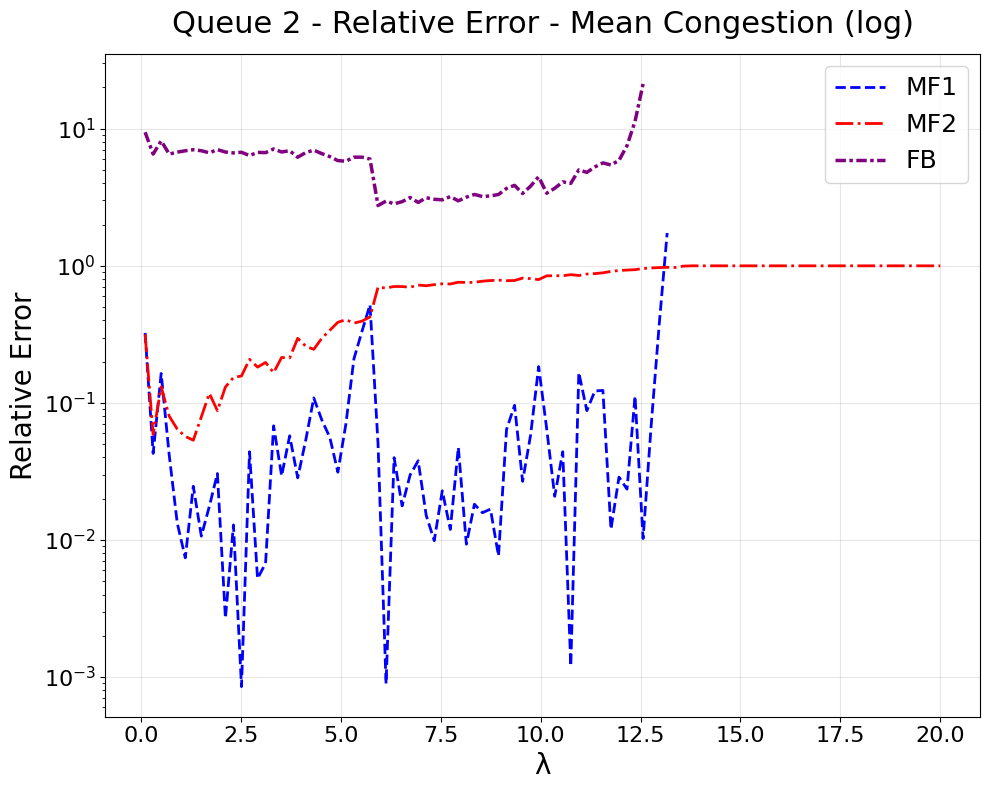}
        \caption{Relative Mean Congestion for queue 2 }
        \label{fig:MWQ4}
    \end{subfigure}
     \begin{subfigure}{0.48\textwidth}
        \centering
        \includegraphics[width=\textwidth]{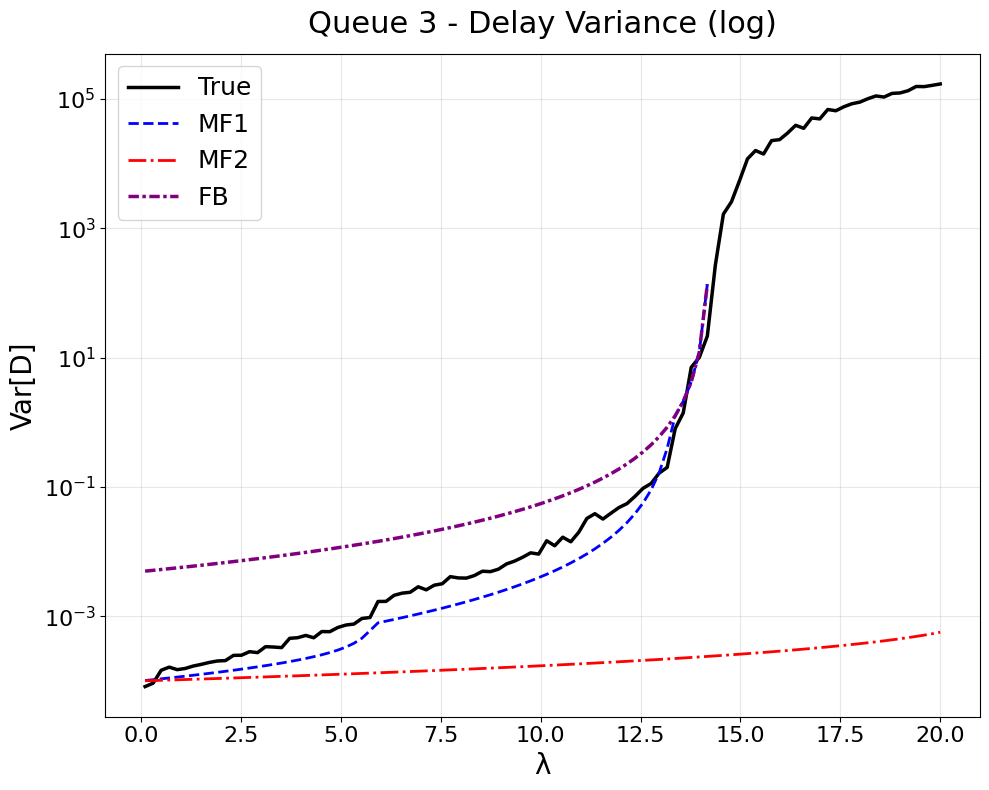}
        \caption{Variance Delay for queue 3 }
        \label{fig:BPQ4}
    \end{subfigure}
\end{figure}

As in \cite{sarotte2026interferencequeueingnetworksreplica}, we use the
standard stationary $M/M/1$ formulas to compute the mean queue length,
the mean and variance of the sojourn time, and the busy probability of
each queue for which the corresponding approximation is stable. Since
the queues need not have the same stationary distribution, we report
these quantities separately for each queue.

For the configuration considered here, Mean-Field~1 gives a more
accurate estimate of the mean queue length than the full-buffer
approximation over a broad range of arrival rates. For example, at
$\lambda \approx 2.5$, the relative error for queue~3 is about $10^{-3}$
under Mean-Field~1 and between $6$ and $7$ under the full-buffer
approximation, a difference of more than three orders of magnitude
(Figure~\ref{fig:MWQ4}(d)).

The busy probabilities in Figure~\ref{fig:BPQ4}(c)
are consistent with the conjecture that, in the common stability region,
Mean-Field~1 provides an upper bound on the stationary busy probability
of the original queue and Mean-Field~2 provides a lower bound.
For the queue shown here, the gap between Mean-Field~2 and the simulated
busy probability appears larger than in the symmetric examples
of \cite{sarotte2026interferencequeueingnetworksreplica}.

\subsection{Heuristic for the stability zone}

We consider the Markovian setting defined in \Cref{eq:generator},
with a common arrival rate $\lambda$ across queues. Our goal is to
develop a computationally inexpensive heuristic, based on the
Mean-Field~1 approximation, to estimate the order in which queues
lose stability as $\lambda$ increases.

We solve the associated fixed-point equation numerically using a fixed-point solver in Python. Starting from
a low arrival rate, we progressively increase $\lambda$ and track
the components of the fixed-point solution that reach~$1$.
Each newly saturated component is interpreted as indicating the
loss of stability of the corresponding queue. This procedure yields
an estimated destabilization order, allowing for ties when several
components reach~$1$ at the same step.

The intervals of arrival rates over which the set of saturated
components remains unchanged are referred to as heuristic stability
intervals. Their endpoints approximate the transition thresholds,
with a resolution determined by the arrival-rate step size.

\begin{algorithm}[htbp]
\caption{Mean-field heuristic for estimating the destabilization order}
\label{alg:mf-destabilization}
\begin{algorithmic}[1]
\Require Arrival-rate grid
         $0 \leq \lambda_0 < \cdots < \lambda_K$;
         saturation tolerance $\varepsilon > 0$;
         initial guess $\boldsymbol{p}^{\mathrm{init}}$
\Ensure Estimated destabilization groups and transition brackets

\State $\mathcal{S}_{\mathrm{prev}} \gets \varnothing$
\State $\mathcal{H} \gets [\,]$
\State $\Lambda \gets [\,]$

\For{$k = 0,\ldots,K$}
    \State Compute $p^{(k)}$ satisfying
    $p^{(k)}=F(p^{(k)})$
    using a Fixed point solver, initialized at
    $\boldsymbol{p}^{\mathrm{init}}$
    \If{the solver fails to converge}
        \State \Return $\mathcal{H}$ and a convergence-failure flag
    \EndIf

    \State $\mathcal{S}_k \gets
    \{i : p_i^{(k)} \geq 1 - \varepsilon\}$

    \If{$k = 0$}
        \State Record $\mathcal{S}_0$ as the initially saturated set
    \Else
        \State $\mathcal{N}_k \gets
        \mathcal{S}_k \setminus \mathcal{S}_{\mathrm{prev}}$
        \If{$\mathcal{N}_k \neq \varnothing$}
            \State Append
            $\mathcal{S}_k$
            to $\mathcal{H}$
            \State Append $\lambda_k$ to $\Lambda$
        \EndIf
    \EndIf

    \State $\mathcal{S}_{\mathrm{prev}} \gets \mathcal{S}_k$
\EndFor

\State \Return $\mathcal{H}$, $\Lambda$
\end{algorithmic}
\end{algorithm}
 
For the configuration in Section 4.1.2, the fixed-point
algorithm gives the following results. 
\begin{itemize}
\item $l:r\mapsto\frac{1}{r^3}$, $N=6$, $B=100$ 
\item $ \psi_c=[1.36,
  4.96,
  2.45,
  1.77,
  4.70,
  2.16].$

  \item $\mu^*
=
[7.76,
2.39,
3.20,
3.87,
2.38,
2.36].$
    \item $\Lambda=[2.40, 2.40, 3.02, 3.32, 4.59, 7.76]$
 \item $ \mathcal{H}=[[2, 5],
  [2, 5],
  [2, 5, 6],
  [2, 3, 5, 6],
  [2, 3, 4, 5, 6],
  [ 1, 2, 3, 4, 5,6]]$

\end{itemize}
Figure 5 shows trajectories of the original system at arrival
rates between the predicted thresholds and above the
final threshold.

\begin{remark}
    The algorithm's ability to predict the order in which queues become
    unstable has only been assessed empirically, through simulations
    of a finite number of instances.
\end{remark}

\begin{remark}
    The value of $\lambda$ at which the algorithm predicts that an
    additional queue becomes unstable does not appear to coincide
    exactly with the onset of queue growth observed in simulations.
    However, this discrepancy should be interpreted with caution:
    finite simulation horizons may fail to reveal instability that
    manifests itself only after a long transient. At present, we
    cannot quantify the difference between the true stability
    threshold and the threshold predicted by the algorithm. But we believe that one can still use this threshold to have an idea of the order of magnitude of the real one. 
\end{remark}

To illustrate the practical relevance of our framework, consider a
wireless network deployed in a village, where each household is served
by a dedicated downlink and all links share the same spectrum.
Households may have different traffic requirements, which the operator
must accommodate through an appropriate network configuration.

For a specified scenario of increasing traffic demand, our analysis
characterises the order in which queues become unstable. This order
helps identify the links whose stability is lost first, while the
associated stability thresholds allow the operator to assess whether
the existing configuration can support the requested traffic loads.
Importantly, an assessment based solely on service rates under full
saturation may give a misleading picture of these vulnerabilities,
because interference depends on the coupled activity of the queues.

If the existing configuration cannot support the users' requirements,
the operator must adapt the network, for example by modifying its
deployment or resource-allocation policy. Our framework can inform
this assessment by identifying stability bottlenecks and evaluating
candidate configurations. It can also help to evaluate the performance of the deployed network in terms of delay, queue length, and other performance
measures that can be computed from $M/M/1$ formulas.

\begin{figure}[H]
    \centering
    \begin{subfigure}{0.48\textwidth}
        \centering
        \includegraphics[width=\textwidth]{config_contre_example1.png}
        \caption{Locations of the six queues}
        \label{fig:fixed_point}
    \end{subfigure}
    \hfill
    \begin{subfigure}{0.48\textwidth}
        \centering
        \includegraphics[width=\textwidth]{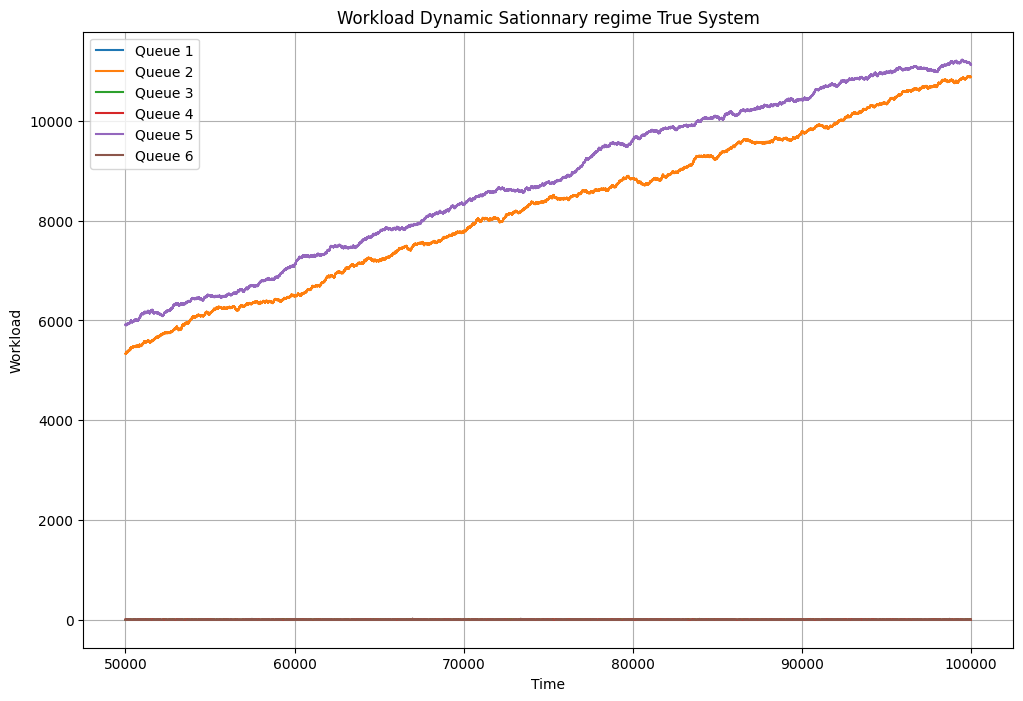}
        \caption{$\lambda=2.5$}
        \label{fig:wasserstein_distance}
    \end{subfigure}
    \begin{subfigure}{0.48\textwidth}
        \centering
        \includegraphics[width=\textwidth]{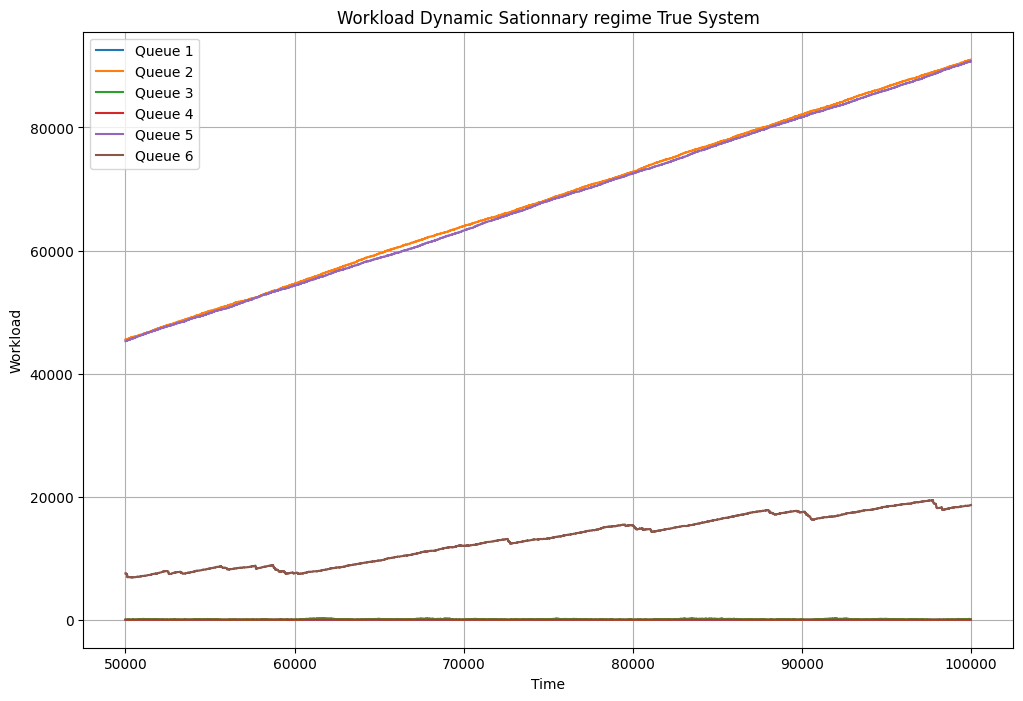}
        \caption{$\lambda=3.3$}
        \label{fig:wasserstein_distance}
    \end{subfigure}
    \begin{subfigure}{0.48\textwidth}
        \centering
        \includegraphics[width=\textwidth]{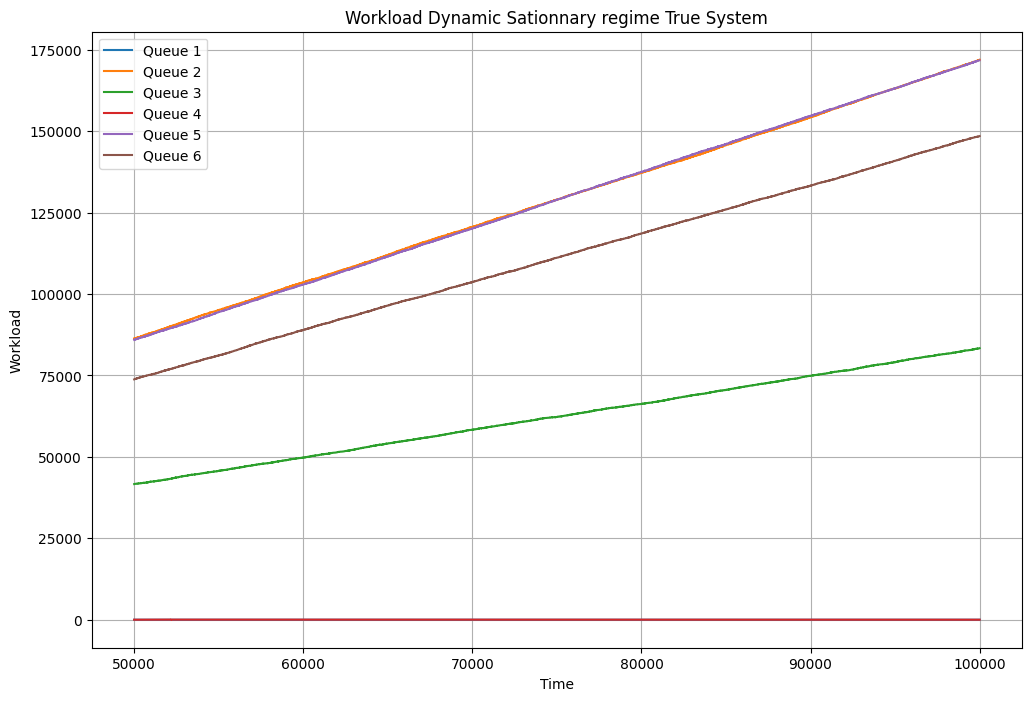}
        \caption{$\lambda=4.1$ }
        \label{fig:wasserstein_distance}
    \end{subfigure}
     \begin{subfigure}{0.48\textwidth}
        \centering
        \includegraphics[width=\textwidth]{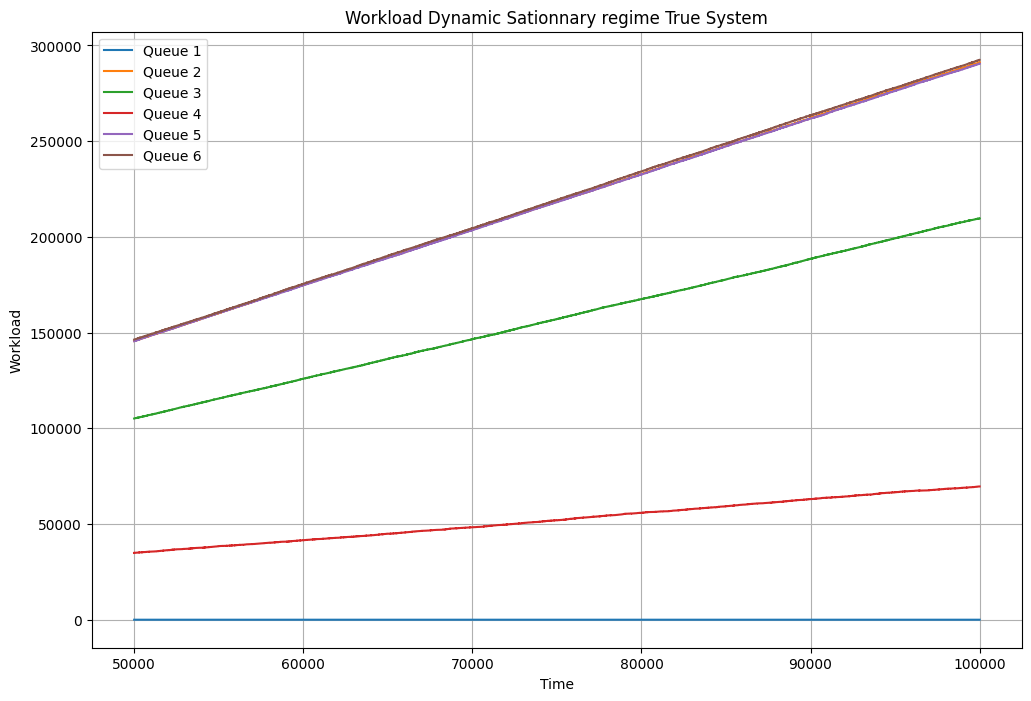}
        \caption{$\lambda=5.3$ }
        \label{fig:wasserstein_distance}
    \end{subfigure}
    \begin{subfigure}{0.48\textwidth}
        \centering
        \includegraphics[width=\textwidth]{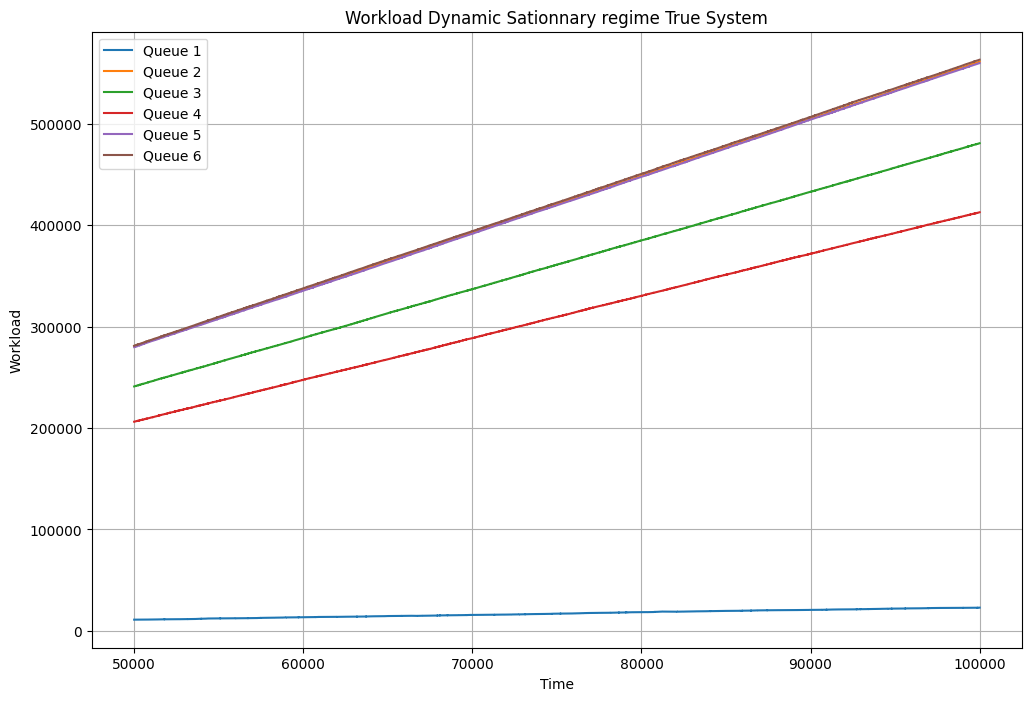}
        \caption{$\lambda=8$}
        \label{fig:wasserstein_distance}
    \end{subfigure}
    \caption{Stability region predicted by fixed point algorithm}
    \label{fig:comparaison_figures}
\end{figure}

\section{Conclusion}
In this paper, we extended stability results for queueing systems with
partially decreasing service allocations and uniform limits at infinity
from a Markovian setting to a class of stationary ergodic environments, assuming that all queues start empty. 
The extension relies on Loynes'-type arguments and allows arrival and
service rates to be modulated by the environment.

We then applied these results to a spatially heterogeneous bipolar
network. Even with identical nominal arrival rates, the order in which
queues become unstable is not determined solely by their service rates
under full saturation. Identifying this order through the resulting
stability criteria can, however, be computationally demanding, as the
relevant quantities are generally not available in closed form.

To address this difficulty, we introduced mean-field approximations.
These approximations can capture the order in which
queues become unstable at a substantially lower
computational cost. They also provide estimates of each
queue’s performance measures within its stability region. 

\appendix

\section{Appendix}

\begin{proof}(Lemma 2.4)
Applying the uniform-limit assumption with
$\mathcal{S} = \{j\}$, and using the finiteness of
$\mathcal{N}$, choose an integer $R \geq 1$ such that,
for every $i,j \in \mathcal{N}$,
\[
    \left|
        \mu_i(q)
        - \mu_i^{\{j\}}(q_{\{j\}^c})
    \right|
    \leq 1
    \qquad \text{whenever } q_j \geq R.
\]
Consequently, if $q$ and $q'$ differ only in their
$j$th coordinate, with $q_j,q'_j \geq R$, then
\[
    |\mu_i(q) - \mu_i(q')| \leq 2.
\]

For any $q \in \mathbb{Z}_+^N$, define
\[
    q^{(R)} := (\min\{q_j,R\})_{j \in \mathcal{N}}.
\]
Replacing successively each coordinate exceeding $R$
by $R$ yields
\[
    |\mu_i(q) - \mu_i(q^{(R)})| \leq 2N.
\]
Since $q^{(R)}$ belongs to the finite set
$\{0,\ldots,R\}^N$, it follows that
\[
    \sup_{q \in \mathbb{Z}_+^N} \mu_i(q)
    \leq
    \max_{x \in \{0,\ldots,R\}^N} \mu_i(x) + 2N
    < \infty.
\]
Taking the maximum over $i \in \mathcal{N}$
completes the proof.
\end{proof}

\begin{lemma}
    (Strong law of large numbers for martingale difference sequences).
    Let \((N_n)_{n \ge 1}\) be a martingale difference sequence such that
\[
\sum_{n=1}^{\infty} \frac{\mathbb{E}[N_n^{2}]}{n^{2}} < \infty,
\]
then
\[
\frac{1}{N}\sum_{n=1}^{N} N_n \xrightarrow[N \to \infty]{\text{a.s.}} 0.
\]

\end{lemma}
\begin{proof}
    The proof is based on \cite{MSE:MartingaleLLN}. We give it here for completeness. 
    If 
\[
\sum_{n=1}^{\infty} \frac{\mathbb{E}[N_n^{2}]}{n^{2}} < \infty,
\]
the martingale 
\[
Y_N = \sum_{n=1}^{N} \frac{N_n}{n}, \qquad N \ge 1,
\]
is bounded in \(L^{2}\), therefore it converges almost surely (and in \(L^{2}\)).  
Therefore, by Kronecker's lemma,
\[
\frac{1}{N} \sum_{n=1}^{N} N_n \xrightarrow[N \to \infty]{\text{a.s.}} 0.
\]

\end{proof}

\begin{corollary}
    Take $M_n$ a square integrable martingale such that $\mathbb{E}[M_n^2]\leq n$. Then $\frac{1}{n}M_n \xrightarrow{a.s}0$
\end{corollary}

\begin{proof}
    Take $N_n=M_n-M_{n-1}$ in the last lemma. We have:
\[
\sum_{n=1}^{N} \frac{\mathbb{E}[N_n^{2}]}{n^{2}}
= \sum_{n=1}^{N} \frac{\mathbb{E}[M_n^{2}] - \mathbb{E}[M_{n-1}^{2}]}{n^{2}}
= \frac{\mathbb{E}[M_N^{2}]}{N^{2}}
  - \sum_{n=2}^{N} \mathbb{E}[M_{n-1}^{2}]
    \left( \frac{1}{n^{2}} - \frac{1}{(n-1)^{2}} \right).
\]

The assumption that \(\mathbb{E}[M_n^{2}] = O(n)\) implies that
\[
\mathbb{E}[M_{n-1}^{2}]
\left( \frac{1}{(n-1)^{2}} - \frac{1}{n^{2}} \right)
= O\!\left( \frac{1}{n^{2}} \right).
\]

Therefore,
\[
\sum_{n=1}^{\infty} \frac{\mathbb{E}[N_n^{2}]}{n^{2}} < \infty.
\]
Hence last with previous lemma we have: 
\begin{align}
    &\frac{1}{N}\sum_{n=1}^{N} N_n \xrightarrow[N \to \infty]{\text{a.s.}} 0\\
    &\implies \frac{1}{N}M_N \xrightarrow{a.s}0
\end{align}

\end{proof}

\begin{remark}
    The result is stated for discrete-time martingales, whereas we apply it to a continuous-time martingale in (42). For the martingale $M$ in~(42), monotonicity of the potential departure
count and the bound $\overline\mu$ on its intensity give
$M(n)-\overline\mu \le M(t) \le M(n+1)+\overline\mu$ for $n\le t\le n+1$.
Dividing by $t$, the discrete-time result yields $M(t)/t\to0$ almost surely.
\end{remark}

\begin{proposition}(Continuity of the rate within the stability region)
    Use Lemma 6 of \cite{Borst_2007} and remark that hypothesis of tightness of a family of law within a stability region is assured by the monotony of the system.     
\end{proposition}

\section{Random walks in the quarter plane}

Consider a random walk with state space \(\mathbb{N}^2\). We decompose the
state space into four regions:
\[
\mathbb{N}^2
=
S\cup S'\cup S''\cup\{(0,0)\},
\]
where
\[
\left\{
\begin{aligned}
S   &= \{(i,j)\in\mathbb{N}^2 : i>0,\ j>0\},\\
S'  &= \{(i,0)\in\mathbb{N}^2 : i>0\},\\
S'' &= \{(0,j)\in\mathbb{N}^2 : j>0\}.
\end{aligned}
\right.
\]

The distribution of the increment depends on the region occupied by the
random walk. For an increment \((i,j)\), denote the corresponding transition
probabilities in \(S\), \(S'\), \(S''\), and at the origin by
\[
P_{ij},\qquad P'_{ij},\qquad P''_{ij},\qquad P^0_{ij},
\]
respectively.

The recurrence properties of the random walk are characterized in terms of
the following mean increment vectors:
\[
\left\{
\begin{aligned}
\vec{M}
&=
(M_x,M_y)
=
\left(
\sum_{i,j} iP_{ij},
\sum_{i,j} jP_{ij}
\right),\\
\vec{M}'
&=
(M'_x,M'_y)
=
\left(
\sum_{i,j} iP'_{ij},
\sum_{i,j} jP'_{ij}
\right),\\
\vec{M}''
&=
(M''_x,M''_y)
=
\left(
\sum_{i,j} iP''_{ij},
\sum_{i,j} jP''_{ij}
\right).
\end{aligned}
\right.
\]

\begin{theorem}[See \cite{fayolle2017random}]
Assume that \(\vec{M}\neq \vec{0}\). Then the random walk is ergodic if and
only if one of the following three sets of conditions holds:
\begin{enumerate}
    \item
    \[
    \begin{cases}
    M_x<0,\\
    M_y<0,\\
    M_xM'_y-M_yM'_x<0,\\
    M_yM''_x-M_xM''_y<0;
    \end{cases}
    \]

    \item
    \[
    M_x<0,\qquad
    M_y\geq 0,\qquad
    M_yM''_x-M_xM''_y<0;
    \]

    \item
    \[
    M_x\geq 0,\qquad
    M_y<0,\qquad
    M_xM'_y-M_yM'_x<0.
    \]
\end{enumerate}
\end{theorem}

\paragraph{Application to two queues with identical arrival rates}

Consider two queues with the same arrival rate \(\lambda\). The service rate
of each queue depends on whether the other queue is empty. More precisely,
the service rate of a queue is lower when the other queue is nonempty because
of the additional interference.

The embedded jump chain can be represented as a random walk in the quarter
plane. The transition probabilities in the three nontrivial regions are as
follows.

\begin{enumerate}
    \item In the interior \(S\), both queues are nonempty:
    \[
    \begin{cases}
    P_{01}=P_{10}
    =
    \dfrac{\lambda}{\mu_1^*+\mu_2^*+2\lambda},\\[2mm]
    P_{0,-1}
    =
    \dfrac{\mu_2^*}{\mu_1^*+\mu_2^*+2\lambda},\\[2mm]
    P_{-1,0}
    =
    \dfrac{\mu_1^*}{\mu_1^*+\mu_2^*+2\lambda}.
    \end{cases}
    \]

    \item On the horizontal axis \(S'\), only queue \(1\) is nonempty:
    \[
    \begin{cases}
    P'_{01}=P'_{10}
    =
    \dfrac{\lambda}{\mu_1^{**}+2\lambda},\\[2mm]
    P'_{-1,0}
    =
    \dfrac{\mu_1^{**}}{\mu_1^{**}+2\lambda},\\[2mm]
    P'_{0,-1}=0.
    \end{cases}
    \]

    \item On the vertical axis \(S''\), only queue \(2\) is nonempty:
    \[
    \begin{cases}
    P''_{01}=P''_{10}
    =
    \dfrac{\lambda}{\mu_2^{**}+2\lambda},\\[2mm]
    P''_{-1,0}=0,\\[2mm]
    P''_{0,-1}
    =
    \dfrac{\mu_2^{**}}{\mu_2^{**}+2\lambda}.
    \end{cases}
    \]
\end{enumerate}

The corresponding mean increment vectors are therefore
\[
\left\{
\begin{aligned}
\vec{M}
&=
\left(
\frac{\lambda-\mu_1^*}
     {\mu_1^*+\mu_2^*+2\lambda},
\frac{\lambda-\mu_2^*}
     {\mu_1^*+\mu_2^*+2\lambda}
\right),\\[2mm]
\vec{M}'
&=
\left(
\frac{\lambda-\mu_1^{**}}
     {\mu_1^{**}+2\lambda},
\frac{\lambda}
     {\mu_1^{**}+2\lambda}
\right),\\[2mm]
\vec{M}''
&=
\left(
\frac{\lambda}
     {\mu_2^{**}+2\lambda},
\frac{\lambda-\mu_2^{**}}
     {\mu_2^{**}+2\lambda}
\right).
\end{aligned}
\right.
\]

\section{Use of AI}

We made extensive use of AI tools to revise the prose of the manuscript
and to improve the efficiency of the code used in our numerical
experiments. During the project, these tools also helped us identify
the work of Borst, Jonckheere and Leskel\"a~\cite{Borst_2007}, who
obtained a recursive stability criterion for parallel queues with
coupled service rates in a Markovian setting.

AI assistance was particularly helpful in formalizing the convergence
of the departure indicators in Lemma~3.16 and in completing the final
step of the proof of Proposition~3.29, where convergence in probability
to zero rules out an almost surely strictly positive lower limit.

\bibliographystyle{IEEEtran}
\bibliography{biblio}

\end{document}